\documentclass[11pt]{article}
\usepackage[top=2.54cm, bottom=2.54cm, left=2.5cm, right=2.5cm]{geometry}

\usepackage[T1]{fontenc}
\usepackage[utf8]{inputenc}
\usepackage{lmodern}
\usepackage{microtype}

\usepackage[tbtags]{mathtools}
\usepackage{amssymb, latexsym}
\usepackage{amsthm}
\usepackage{mathrsfs}

\usepackage{aliascnt}

\usepackage{xcolor}
\usepackage[numbers,sort&compress]{natbib}
\usepackage{etoolbox}

\usepackage[colorlinks=true, linkcolor=blue, citecolor=blue, urlcolor=magenta]{hyperref}
\usepackage[nameinlink,capitalize]{cleveref}

\usepackage{lineno}

\usepackage{graphicx}
\usepackage{appendix}
\usepackage{fancyhdr}

\usepackage[shortlabels]{enumitem}

\usepackage{float}
\usepackage{pict2e}
\usepackage{tikz}
\usepackage{tikz-3dplot}
\usepackage{tkz-graph}
\usetikzlibrary{arrows,shapes,chains}
\usepackage {verbatim}
\usepackage{scalerel}

\allowdisplaybreaks[4]
\numberwithin{equation}{section}

\theoremstyle{plain}
\newtheorem{theorem}{Theorem}[section]

\newaliascnt{lemma}{theorem}
\newtheorem{lemma}[lemma]{Lemma}
\aliascntresetthe{lemma}

\newaliascnt{corollary}{theorem}
\newtheorem{corollary}[corollary]{Corollary}
\aliascntresetthe{corollary}

\theoremstyle{remark}

\newaliascnt{remark}{theorem}
\newtheorem{remark}[remark]{Remark}
\aliascntresetthe{remark}

\theoremstyle{definition}

\newaliascnt{definition}{theorem}
\newtheorem{definition}[definition]{Definition}
\aliascntresetthe{definition}

\newaliascnt{conjecture}{theorem}

\aliascntresetthe{conjecture}

\newaliascnt{problem}{theorem}
\newtheorem{problem}[problem]{Problem}
\aliascntresetthe{problem}

\newaliascnt{question}{theorem}
\newtheorem{question}[question]{Question}
\aliascntresetthe{question}

\newaliascnt{proposition}{theorem}

\aliascntresetthe{proposition}

\newaliascnt{claim}{theorem}
\newtheorem{claim}[claim]{Claim}
\aliascntresetthe{claim}

\newaliascnt{observation}{theorem}

\aliascntresetthe{observation}

\newaliascnt{fact}{theorem}

\aliascntresetthe{fact}

\crefname{theorem}{Theorem}{Theorems}
\crefname{lemma}{Lemma}{Lemmas}
\crefname{corollary}{Corollary}{Corollaries}

\crefname{remark}{Remark}{Remarks}
\crefname{problem}{Problem}{Problems}
\crefname{question}{Question}{Questions}
\crefname{conjecture}{Conjecture}{Conjectures}

\crefname{definition}{Definition}{Definitions}
\crefname{proposition}{Proposition}{Propositions}
\crefname{claim}{Claim}{Claims}
\crefname{observation}{Observation}{Observations}
\crefname{fact}{Fact}{Facts}

\newcommand{\E}{\mathbb E}
\newcommand{\Pb}{\mathbb P}

\newcommand{\eps}{\varepsilon}

\title{Vanishing $\ell$-degree Tur\'an densities: characterization and complexity}
\author{Hao Lin\thanks{School of Mathematical Sciences, University of Science and Technology of China, Hefei, Anhui 230026, China. Email: \texttt{haolinz6@ustc.edu.cn}.}
\qquad
Wenling Zhou\thanks{School of Mathematics, Shandong University, Jinan, Shandong 250100, China. 
Research supported by the National Natural Science Foundation of China (No.~12401457), Shandong Provincial Natural Science Foundation (No.~ZR2024QA067), China Postdoctoral Science Foundation (No.~2024M761780), and Young Talent of Lifting engineering for Science and Technology in Shandong, China (No.~SDAST2025QTA074).
}
}
\date{}

\begin{document}
\maketitle

\begin{abstract}
Let $k>\ell\ge 1$. 
The $\ell$-degree Tur\'an density $\pi_\ell(F)$ of a $k$-uniform hypergraph $F$ is the asymptotic threshold for the normalized minimum $\ell$-degree that forces a copy of $F$.
For $\ell = 1$, a famous result of Erd\H{o}s asserts that $\pi_1(F)=0$ if and only if $F$ is $k$-partite, whereas for $\ell\ge 2$ the class of $k$-uniform hypergraphs $F$ with $\pi_\ell(F)=0$ is much broader.
In this paper, we investigate the problem for their vanishing densities.

We characterize the $k$-uniform hypergraphs $F$ for which $\pi_\ell(F)=0$, thereby resolving a problem posed by Ding, Lamaison, Liu, Wang and Yang.
We show that these are precisely the hypergraphs admitting a \emph{$(k-\ell)$-layered coloring}, a new notion combining a vertex ordering, a layer structure and a pair coloring.
This recovers the theorem of Erd\H{o}s for $\ell=1$ and extends the recent characterization for $(k,\ell)=(3,2)$.
Furthermore, the characterization can be extended to finite families of $k$-uniform hypergraphs.

As applications, we show that for every $k\ge 3$ and $1\le\ell<k$, deciding whether $\pi_\ell(F)=0$ is $\mathrm{NP}$-complete, which is in contrast to the graph case.
We also determine how many consecutive edges must be deleted from a $k$-uniform tight cycle to obtain vanishing $\ell$-degree Tur\'an density, extending results of Piga, Sales and Sch\"ulke.
\end{abstract}

\section{Introduction}
A central problem in Extremal Combinatorics, initiated by Tur\'an~\cite{Tur-1941}, asks how dense a large graph or hypergraph can be while avoiding a fixed subgraph. 
For an integer $k\ge 2$, a \emph{$k$-uniform hypergraph}, or simply a \emph{$k$-graph}, is a pair $H=(V,E)$ with $E\subseteq \binom{V}{k}$. 
The \emph{Tur\'an number} $\operatorname{ex}(n,F)$ of a $k$-graph $F$ denotes the maximum number of edges in an $n$-vertex $k$-graph $H$ that is {\it $F$-free}, i.e., containing no copy of $F$ as a subgraph. 
The standard averaging argument shows that $\operatorname{ex}(n,F)/\binom nk$ is non-increasing in $n$, so we may legitimately define the \emph{Tur\'an density} of $F$ by
\[ \pi(F)=\lim_{n\to\infty}\frac{\operatorname{ex}(n,F)}{\binom nk}. \]

The study of Tur\'an densities has been the focus of extensive research.
For graphs, Tur\'an densities are well understood. 
Mantel's theorem~\cite{Man-1907} and Tur\'an's theorem~\cite{Tur-1954} yield the exact Tur\'an numbers of complete graphs, while the celebrated Erd\H{o}s--Stone--Simonovits theorem~\cite{ES-1946-BAMS, ES-1966} determines the Tur\'an density $\pi(F)=1-\frac{1}{\chi(F)-1}$ for every graph $F$ with chromatic number $\chi(F)\ge 2$. 
For $k\ge 3$, however, it is notoriously difficult to understand the Tur\'an density $\pi(F)$ for general $k$-graphs $F$. 
Even the Tur\'an densities of two of the simplest $3$-graphs, the complete $3$-graph $K^{(3)}_4$ on four vertices and the $3$-graph $K^{(3)-}_4$ obtained from it by deleting one edge, remain unknown~\cite{BT-2011-CPC, Erd-1977-JGT, FF-1984-DM, JPS+26}; see Keevash~\cite{Kee-2011} for a survey.

A $k$-graph is \emph{$k$-partite} if its vertices can be partitioned into $k$ classes so that every edge meets each class exactly once.
In the area of hypergraph Tur\'an density, Erd\H{o}s gave the following beautiful result:
\begin{theorem}[Erd\H{o}s~{\cite{Erd-1964-Israel}}]\label{r-partite}
For every $k$-graph $F$, $\pi(F)=0$ if and only if $F$ is $k$-partite.
\end{theorem}
Note that if $F$ is not $k$-partite, then every complete $k$-partite $k$-graph is $F$-free.
Taking the balanced complete $k$-partite $k$-graph gives an $F$-free $k$-graph of asymptotic edge density $k!/k^k$. 
This implies that if $\pi(F) \ne 0$, then one has $\pi(F)\ge k!/k^k$.

\subsection{$\ell$-degree Tur\'an density}
Let $H$ be an $n$-vertex $k$-graph and let $1\le\ell<k$. 
For an $\ell$-set $S\subseteq V(H)$, its \emph{degree} $d_H(S)$ is the number of edges of $H$ containing $S$. 
The \emph{minimum $\ell$-degree} of $H$ is
\[
 \delta_\ell(H)=\min\bigl\{d_H(S):S\in\tbinom{V(H)}{\ell}\bigr\}.
\]
When $\ell=1$, the minimum $1$-degree provides another way to view the Tur\'an density. 
Indeed, $\pi(F)$ is the supremum of all $d\in[0,1]$ such that, for arbitrarily large $n$, there is an $n$-vertex $F$-free $k$-graph in which every vertex lies in at least $d\binom{n-1}{k-1}$ edges. 
Similarly, one can also study analogous problems for $\ell>1$.
Define $\operatorname{ex}_\ell(n,F)$ as the maximum $\delta_\ell(H)$ over all $n$-vertex $F$-free $k$-graphs $H$. The \emph{$\ell$-degree
Tur\'an density} is defined as
\[ \pi_\ell(F)=\lim_{n\to\infty}
 \frac{\operatorname{ex}_\ell(n,F)}{\binom{n-\ell}{k-\ell}}. \]
For a nonempty $k$-graph family $\mathcal F$, the same definition
applies when $H$ must avoid every member of~$\mathcal F$. Mubayi and
Zhao~\cite{MZ-2007} first introduced the \emph{codegree Tur\'an density},
the case $\ell=k-1$, and proved that the limit exists in this case.
Later, Lo and Markstr\"om~\cite{LM-2014} established existence for all
$1\le\ell<k$. 
By averaging over the $(\ell+1)$-sets containing a given $\ell$-set,  we have the following relation:
\begin{equation}\label{eq:density-monotonicity}
 \pi(F)=\pi_1(F)\ge\pi_2(F)\ge\cdots\ge\pi_{k-1}(F) \qquad (k\ge3).
\end{equation}
It follows from \cref{r-partite} that $k$-partiteness suffices for $\pi_\ell(F)=0$ for every $1\le\ell<k$.
However, the converse can fail already for $\ell=2$.
In fact, for $(k, \ell) = (3, 2)$, Piga, Sales and Sch\"ulke~\cite{PSS-2023-CPC} proved that deleting one edge from a tight cycle $C_t^{(3)}$ of any length $t\ge5$ gives a $3$-graph of zero codegree Tur\'an density.
Note that when $3\nmid t$, the resulting 3-graphs are not $3$-partite, which shows that for $\ell \ge 2$, the class of zero-density $k$-graphs extends far beyond the $k$-partite $k$-graphs.
Thus, Ding, Lamaison, Liu, Wang and Yang~\cite{DLLWY-2025-JLMS} proposed the following interesting problem.
\begin{problem}[{\cite[Problem~6.4]{DLLWY-2025-JLMS}}]
\label{prob:degree-zero}
For $k>\ell\ge2$, characterize all $k$-graphs $F$ with $\pi_\ell(F)=0$.
\end{problem}
Piga and Sch\"ulke~\cite{PS-2026-BLMS} proved that, for every $k\ge3$, there are $k$-graphs with arbitrarily small positive codegree Tur\'an density. 
Later, Ai, Ding, Liu and Yang~\cite{ADL+26} showed that, for every $k>\ell\ge2$, zero is an accumulation point of the $\ell$-degree Tur\'an densities of single $k$-graphs. 
This absence of a gap above zero makes \cref{prob:degree-zero} more delicate than its classical
counterpart. 
More precisely, for $\ell=1$, the balanced complete $k$-partite construction gives the same lower bound $\pi(F)\ge k!/k^k$ for every $F$ of positive Tur\'an density; 
while for $\ell\ge2$, no positive lower bound independent of $F$ is possible.

The first case beyond classical Tur\'an density is $(k,\ell)=(3,2)$.
Ding, Lamaison, Liu, Wang and Yang~\cite{DLLWY-2025-JLMS} proved that every $3$-graph of zero codegree Tur\'an density has zero uniform Tur\'an density, and that the converse holds for layered $3$-graphs.
A $k$-graph is \emph{layered} if its vertices can be assigned integer labels so that each edge has a unique vertex of maximum label and this label determines the multiset of labels on the edge.

A $3$-graph $F$ has zero uniform Tur\'an density if, for every $d\in(0,1]$, there exist $\eta>0$ and $n_0$ such that every $3$-graph $H$ on $n\ge n_0$ vertices contains $F$ whenever $e(H[U])\ge d\binom{|U|}{3}-\eta n^3$ for all $U\subseteq V(H)$, where $H[U]$ denotes the subgraph induced by $U$.
Reiher, R\"odl and Schacht~\cite{RRS-2018-JLMS-vanishing} showed that this property is equivalent to the existence of a \emph{$2$-vanishing order} of $V(F)$, an order in which each pair occupies the same two positions in every edge containing it.
The remaining question was whether every $3$-graph of zero codegree density is layered. 
Recently, King, Piga, Sales and Sch\"ulke~\cite{king2026characterizing} and, independently, Yang, Fang and Chen~\cite{YangFangChen} answered this question affirmatively, completing the following characterization.
\begin{theorem}
\label{thm:zero-codegree-three}
For every $3$-graph $F$, $\pi_2(F)=0$ if and only if $F$ is layered and admits a $2$-vanishing order.
\end{theorem}
The layered condition can also be extended to higher uniformity. 
Indeed, Yang, Fang and Chen~\cite{YangFangChen} proved that $\pi_{k-1}(F)=0$ forces layeredness for every $k\ge3$.
Thus, by \eqref{eq:density-monotonicity}, layeredness is therefore necessary whenever $\pi_\ell(F)=0$.

\subsection{Our results}
The characterization for the case $(k,\ell)=(3,2)$ suggests that a characterization should consider both how an edge is assembled and how the positions in two edges agree on their intersection. 
In this paper, we take both constraints into account and thereby give a characterization for all $1\le\ell<k$, which settles \cref{prob:degree-zero} completely.

To this end, we introduce the notion of an \emph{$s$-layered coloring}, where $s=k-\ell$. 
Given a $k$-graph $F$, write
\[ \partial_2F = \left\{ \{u, v\} \in\binom{V(F)}2: \{u,v\}\subseteq e \text{ for some }e\in E(F) \right\} \]
for the \emph{$2$-shadow} of $F$.
Roughly speaking, an $s$-layered coloring consists of an ordering of $V(F)$, two labels for each vertex specifying its \emph{layer} and its \emph{role}, and a coloring of $\partial_2F$. 
The order lists the vertices first by layer and then by role. 
In each edge, the last $s$ vertices are precisely those in its highest layer, with roles $1,\cdots,s$. 
Edges with the same highest layer have the same vertex labels at corresponding positions and the same colors
on corresponding pairs. 
Within each edge, the pairs meeting its highest layer have distinct colors. 
For a positive integer $n$, write $[n]=\{1,\cdots,n\}$.
The formal definition follows:

\begin{definition}[$s$-layered coloring]\label{def:layered}
Let $1 \le s<k$, put $\ell=k-s$, and let $F$ be a $k$-graph on $n$ vertices. 
We say that $F$ admits an \emph{$s$-layered coloring} if there exist an ordering $\sigma:V(F)\to[n]$, a layer function $\lambda:V(F)\to[m]$, a role function  $\rho:V(F)\to[s]$, and a coloring function $\chi:\partial_2F\to\mathcal C$, where $m$ is a positive integer and $\mathcal C$ is a finite set of colors, satisfying the following conditions:
\begin{enumerate}[label=(A\arabic*)]
	\item \label{condition1}
	    If $\sigma(u)<\sigma(v)$, then $(\lambda(u),\rho(u))\le(\lambda(v),\rho(v))$ in lexicographic order.
    \item \label{condition2}
	    If $e=\{v_1,\cdots,v_k\}\in E(F)$ and $\sigma(v_1)<\cdots<\sigma(v_k)$, then we have
	    \[ \lambda(v_\ell) < \lambda(v_{\ell+1}) = \cdots = \lambda(v_k), \quad \text{and} 
          \quad \rho(v_{\ell+i})=i \quad\text{for every }i\in[s]. \]
	\item \label{condition3}
		Let $e=\{u_1,\cdots,u_k\}$ and $f=\{v_1,\cdots,v_k\}$ be edges of $F$, both listed in increasing order of $\sigma$.
		If $\lambda(u_k)=\lambda(v_k)$, then we have
        \begin{itemize}
            \item for every $i\in[k]$, $\lambda(u_i)=\lambda(v_i)$ and $\rho(u_i)=\rho(v_i)$;
            \item for every $1\le i<j\le k$, $\chi(u_i, u_j)=\chi(v_i, v_j)$.
        \end{itemize}
	\item \label{condition4}
		For every edge $e=\{v_1,\cdots,v_k\}\in E(F)$ listed in increasing order of $\sigma$, the following $\ell s+\binom{s}{2}$ colors
		\[ \chi(v_i, v_j), \qquad {\rm where} \qquad  1\le i<j\le k \ {\rm and} \ j>\ell,\]
		are pairwise distinct.
	\end{enumerate}
	We call $(\sigma,\lambda,\rho,\chi)$ an \emph{$s$-layered coloring} of $F$.
\end{definition}

\begin{theorem}\label{thm:main}
For every $k$-graph $F$ and every $1\le\ell<k$, we have
\[
 \pi_\ell(F)=0 \quad\Longleftrightarrow\quad
 F\text{ admits a $(k-\ell)$-layered coloring}.
\]
\end{theorem}

In particular, \cref{thm:main} resolves \cref{prob:degree-zero}. 
We note that every $k$-graph admitting a $(k-\ell)$-layered coloring $(\sigma,\lambda,\rho,\chi)$ is layered. Indeed, give each vertex $v$ the integer label $(k-\ell)\lambda(v)+\rho(v)$; these labels are ordered in the same way as the pairs $(\lambda(v),\rho(v))$ in lexicographic order. 
By~\ref{condition2}, the last vertex of every edge is its unique vertex with the largest label, and by~\ref{condition3}, this label determines the labels at all positions of the edge. 
Thus \cref{thm:main} also recovers the result of Yang, Fang and Chen~\cite{YangFangChen} that $\pi_{k-1}(F)=0$ implies that $F$ is layered.

Let us compare \cref{thm:main} with the cases that were known before.
For $\ell=1$, it reduces to \cref{r-partite}, since a $k$-graph admits a $(k-1)$-layered coloring if and only if it is $k$-partite. 
Indeed, let $V_1\cup\cdots\cup V_k$ be a $k$-partition of $F$. 
Put the vertices of $V_1$ in layer~$1$ with role~$1$ and those of $V_{i+1}$ in layer~$2$ with role~$i$ for each $i\in[k-1]$, order the vertices so that $V_1,\cdots,V_k$ appear consecutively in this order, and color each pair in $\partial_2F$ by the set of indices of the two parts it meets.
This gives a $(k-1)$-layered coloring of $F$. 
Conversely, let $(\sigma,\lambda,\rho,\chi)$ be a $(k-1)$-layered coloring of $F$. 
We assign one of $k$ colors to each class of vertices with the same layer and role, treating the layers in increasing order. 
By~\ref{condition2} and~\ref{condition3}, the first vertices of all edges with maximum layer $h$ lie in a common class. 
This class lies in a layer below $h$, so its color has already been assigned, and we assign the remaining $k-1$ colors bijectively to the $k-1$ roles in layer $h$. 
Classes in layers that are not the maximum layer of any edge receive arbitrary colors. 
Then every edge meets each color class exactly once, so the color classes form a $k$-partition of $F$.

For $\ell=k-1$, there is only one role, and the conditions on $\sigma$ and $\lambda$ in~\ref{condition1}--\ref{condition3} say precisely that $\lambda$ witnesses that $F$ is layered. 
The pair coloring $\chi$ records additional information about the order~$\sigma$. 
Suppose that two edges have the same vertex $w$ in their maximum layer, and let $v$ be another common vertex of these edges. 
By~\ref{condition3}, the two edges have the same pair colors at corresponding positions, and by~\ref{condition4}, the pairs containing $w$ have distinct colors within each edge. 
Hence the color $\chi(v,w)$ forces $v$ to occupy the same position in both edges. 
For $k=3$, this property plays the role of the $2$-vanishing order in \cref{thm:zero-codegree-three}; indeed, \cref{thm:zero-codegree-three,thm:main} together show that a $3$-graph admits a $1$-layered coloring if and only if it is layered and admits a $2$-vanishing order.

To prove \cref{thm:main}, we reduce it to the following two results, which correspond to the necessary and sufficient directions, respectively.
The first result shows that, for every $n$, we can construct a $k$-graph $H$ with positive normalized minimum $\ell$-degree that simultaneously avoids all $k$-graphs on at most $n$ vertices that admit no $(k-\ell)$-layered coloring.
And the second result proves that any large $k$-graph $H$ with a positive normalized minimum $\ell$-degree can embed every hypergraph admitting a $(k-\ell)$-layered coloring.
Their proofs are presented in \cref{sec:necessity,sec:sufficient}, respectively.

\begin{theorem}\label{thm:necessity}
Let $n\ge k\ge2$ and $1\le\ell<k$ be integers. 
There exists $\eps=\eps(k,\ell,n)>0$ such that, for every sufficiently large $N$, there is an $N$-vertex $k$-graph $H$ with $\delta_\ell(H)\ge\eps\binom{N-\ell}{k-\ell}$ such that every subgraph of $H$ with at most $n$ vertices admits a $(k-\ell)$-layered coloring.
\end{theorem}

\begin{theorem}\label{thm:sufficiency}
Let $k\ge2$ and $1\le\ell<k$ be integers, and let $F$ be a $k$-graph that admits a $(k-\ell)$-layered coloring. 
For every $\eps>0$, there exists $N_0$ such that every $k$-graph $H$ on $N\ge N_0$ vertices with $\delta_\ell(H)\ge\eps\binom{N-\ell}{k-\ell}$ contains a copy of $F$.
\end{theorem}

We now deduce \cref{thm:main} from \cref{thm:necessity,thm:sufficiency}.
\begin{proof}[Proof of \cref{thm:main}]
If $F$ admits a $(k-\ell)$-layered coloring, then \cref{thm:sufficiency} gives $\pi_\ell(F)=0$. 
Suppose now that $F$ admits no such coloring.
Then we apply \cref{thm:necessity} with $n=|V(F)|$. Each resulting $k$-graph is $F$-free,
since any copy of $F$ in it would admit a $(k-\ell)$-layered
coloring. Hence $\pi_\ell(F)\ge\eps>0$.
\end{proof}

The host $k$-graph in \cref{thm:necessity} depends only on $k$, $\ell$ and $n$, and not on the forbidden $k$-graph. 
Thus, the characterization can also be generalized as the following result for finite forbidden families.
\begin{corollary}\label{cor:finite-family}
Let $k\ge2$ and $1\le\ell<k$ be integers. 
For every finite nonempty family $\mathcal F$ of $k$-graphs, we have
\[
 \pi_\ell(\mathcal F)=0 \quad\Longleftrightarrow\quad
 \text{some }F\in\mathcal F\text{ admits a $(k-\ell)$-layered coloring}.
\]
\end{corollary}

\begin{proof}
If some $F\in\mathcal F$ admits a $(k-\ell)$-layered coloring, then $\pi_\ell(F)=0$ by \cref{thm:sufficiency}, and hence $\pi_\ell(\mathcal F)\le\pi_\ell(F)=0$. 
Conversely, suppose that no member of $\mathcal F$ admits a $(k-\ell)$-layered coloring. 
Then let $n:=\max_{F\in\mathcal F}|V(F)|\ge k$, and $H$ be a $k$-graph given by \cref{thm:necessity} for this $n$. Every subgraph of $H$ with at most $n$ vertices admits a $(k-\ell)$-layered coloring, so $H$ contains no member of $\mathcal F$.
Thus, we have $\pi_\ell(\mathcal F)\ge\eps>0$.
\end{proof}

For $\ell=1$, the conclusion of \cref{cor:finite-family} also holds for infinite families: if no member of $\mathcal F$ is $k$-partite, then the balanced complete $k$-partite $k$-graphs are $\mathcal F$-free, and so $\pi(\mathcal F)\ge k!/k^k$. 
For $k>\ell\ge2$, however, the finiteness assumption cannot be dropped. 
Indeed, Ai, Ding, Liu and Yang~\cite{ADL+26} constructed a family of $k$-graphs $F_1,F_2,\cdots$ with $\pi_\ell(F_i)>0$ for every $i$ and $\pi_\ell(F_i)\to0$. 
The family $\{F_i:i\ge1\}$ thus has $\ell$-degree Tur\'an density zero, whereas each of its finite nonempty subfamilies has positive $\ell$-degree Tur\'an density by \cref{cor:finite-family}. 
For $k>\ell>2$, we~\cite{LinZhou} also showed that the $\ell$-degree Tur\'an density of an infinite family can be strictly smaller than that of each of its finite subfamilies, where the density of the infinite family can take any
prescribed value in~$[0,1)$.

\subsection{Applications}
We now present two applications of \cref{thm:main}. 
The first concerns the computational complexity of recognizing $k$-graphs of zero $\ell$-degree Tur\'an density, and the second determines how many consecutive edges must be deleted from a tight cycle to obtain zero $\ell$-degree Tur\'an density.

We begin with the recognition problem: for fixed $k$ and $\ell$, how difficult is it to decide whether a given $k$-graph $F$ satisfies $\pi_\ell(F)=0$? 
By \cref{thm:main}, this is equivalent to deciding whether $F$ admits a $(k-\ell)$-layered coloring. 
For graphs, this question reduces to testing bipartiteness, which can be done in linear time. 
In contrast, we show that the problem is $\mathrm{NP}$-complete in every higher uniformity.

\begin{theorem}\label{thm:npcomplete}
For every fixed $k\ge3$ and $1\le\ell<k$, deciding whether a given $k$-graph $F$ satisfies $\pi_\ell(F)=0$ is $\mathrm{NP}$-complete.
\end{theorem}

In particular, unless $\mathrm{P}=\mathrm{NP}$, for each fixed $k\ge3$ and $1\le\ell<k$, there is no polynomial-time algorithm that decides whether $\pi_\ell(F)=0$.

By \cref{thm:main}, the recognition problem lies in $\mathrm{NP}$ because a $(k-\ell)$-layered coloring provides a polynomial-size certificate for $\pi_\ell(F)=0$ that can be verified in polynomial time.
And for hardness, we reduce from two classical $\mathrm{NP}$-complete problems, whose precise definitions are recalled in \cref{sec:complexity}. 
For $\ell=1$, by \cref{r-partite} the problem is to decide whether $F$ is $k$-partite, and we reduce from \emph{Graph $k$-Colorability}~\cite{GJS-1976-TCS}, which asks whether the vertices of a given graph can be colored with $k$ colors so that adjacent vertices receive different colors. 
For $2\le\ell<k$, we give a reduction from \emph{Betweenness}~\cite{Opa-1979-Siam}: given a finite set $X$ and a collection of ordered triples $(x_1, x_2, x_3)$ of distinct elements of $X$, decide whether there is an order on $X$ in which $x_2$ lies between $x_1$ and $x_3$ for every prescribed triple.

Our second application concerns tight cycles. 
For $n>k$, the \emph{tight cycle} $C_n^{(k)}$ is the $k$-graph on $n$ cyclically ordered vertices whose edges are the $n$ sets of $k$ cyclically consecutive vertices. 
For $0 \le t<n$, let $F_{k,n,t}$ be the $k$-graph obtained from $C_n^{(k)}$ by deleting $t$ consecutive edges and
retaining all $n$ vertices; by symmetry, it does not matter which $t$ consecutive edges are deleted. 
Recall that Piga, Sales and Sch\"ulke~\cite{PSS-2023-CPC} proved that $\pi_2(F_{3,n,1})=0$ for every $n\ge5$. 
For general $k$, Sarkies~\cite{Sar-2026-Siam} proved that, for $n\ge k+2$, deleting one edge gives zero codegree Tur\'an density exactly when $n\equiv0,\pm1\pmod k$. 
It is therefore natural to ask how many consecutive edges must be deleted from $C_n^{(k)}$ for the $\ell$-degree Tur\'an density to vanish. 
Using \cref{thm:main}, we determine this number for all $k$, $n$ and $\ell$.

\begin{theorem}\label{thm:cycle-minus-edge-degrees}
Let $n>k\ge3$, $1\le\ell<k$, and $0 \le t<n$. 
If $k\mid n$, then $\pi_\ell(F_{k,n,t})=0$. 
Otherwise, let $r\in\{1,\cdots,k-1\}$ be the residue of $n$ modulo $k$. 
Then $\pi_\ell(F_{k,n,t})=0$ if and only if
\[ t\ge k-\ell-1+
 \begin{cases}
   \min\{\ell,\,2k-n\},                   & \text{if } k<n<2k-1,\\[2pt]
   \min\{r,\,k-r,\,\lceil\ell/2\rceil\}, & \text{if } n\ge2k-1.
 \end{cases}
\]
\end{theorem}
 
Suppose that $k\nmid n$. For $\ell=1$, where zero Tur\'an density means $k$-partiteness by \cref{r-partite}, the least number of deletions is $k-1$ for every such $n$. 
At codegree, the answer depends on the cycle length: the least number is $\min\{r,k-r\}$, the distance from $n$ to
the nearest multiple of $k$, when $n\ge2k-1$, and $2k-n$, the distance from $n$ to the next multiple of $k$, when $k<n<2k-1$. 
For instance, although $7\equiv12\pmod5$, zero codegree Tur\'an density requires three consecutive deletions from $C_7^{(5)}$ but only two from $C_{12}^{(5)}$.

\Cref{thm:cycle-minus-edge-degrees} also contains the results mentioned above. 
Taking $t=1$ and $\ell=k-1$, it shows that deleting a single edge gives zero codegree Tur\'an density if and only if $k\mid n$, or $n\ge2k-1$ and $n\equiv\pm1\pmod k$. 
For $n\ge k+2$, this is exactly the condition $n\equiv0,\pm1\pmod k$ of Sarkies~\cite{Sar-2026-Siam}, and for $k=3$ it holds for every $n\ge5$, recovering the result of Piga, Sales and Sch\"ulke~\cite{PSS-2023-CPC}. 
Hence \cref{thm:cycle-minus-edge-degrees} extends these results to an arbitrary number of deleted edges and to every $1\le\ell<k$.

Independently and simultaneously, Ding, Han, Jiang, Lamaison and Liu~\cite{DHJLL-2026} studied $k$-graphs of zero codegree Tur\'an density.
They introduced the notion of a \emph{layered vanishing order} and proved that every $k$-graph admitting such an order has zero codegree Tur\'an density.
They also determined how many consecutive edges must be deleted from $C_n^{(k)}$ to obtain zero codegree Tur\'an density for every $k\ge4$; their result coincides with the case $\ell=k-1$ of \cref{thm:cycle-minus-edge-degrees}.

\subsection{Proof overview and organization}
\label{sub:proof-overview}
By \cref{thm:necessity,thm:sufficiency}, the proof of \cref{thm:main} splits into a construction and an embedding argument. 
In both parts, we view an edge as the union of an $\ell$-set $S_1$, called its \emph{base}, and a $(k-\ell)$-set $S_2$, called an \emph{extension} of $S_1$. 
Thus the minimum $\ell$-degree condition says precisely that every $\ell$-set has
many extensions. 
The two parts face opposite problems. 
In the construction, we need to prescribe which $(k-\ell)$-sets are extensions of a given base, and we have to show that every small subgraph of the resulting $k$-graph admits a $(k-\ell)$-layered coloring. 
In the embedding, the coloring is given, and we have to choose extensions that agree on the vertices shared by different edges.

\paragraph{The construction.}
To prove \cref{thm:necessity}, we construct $H$ randomly so that, in every edge, the vertices of the extension remember the base. 
We color all vertices and all pairs of $[N]$ independently and uniformly at random, and we declare a $k$-set to be an edge if it can be split into a base $S_1$ and a $(k-\ell)$-set $S_2$ such that the colors of the vertices of $S_2$, and of the pairs meeting $S_2$, are prescribed functions of the colors of the vertices and pairs inside $S_1$. 
Conditional on the colors inside $S_1$, every $(k-\ell)$-set disjoint from $S_1$ becomes an extension of $S_1$ in this way with the same probability, which depends only on $k$, $\ell$ and $n$, and the Azuma--Hoeffding inequality~\cite{JRT-2000-book} yields $\delta_\ell(H)\ge\eps\binom{N-\ell}{k-\ell}$ with high probability. 
Thus, the main task is to design the colors so that every subgraph $F\subseteq H$ with at most $n$ vertices admits a $(k-\ell)$-layered coloring. 

Intuitively, if $v$ lies in an extension of a base $S_1$, then, in view of~\ref{condition2}, the vertices of $S_1$ should lie in lower layers than $v$. 
However, the vertices of $S_1$ may themselves lie in extensions of other bases, so the color of $v$ has to record not only the colors inside $S_1$, but also, recursively, those of earlier bases.
Following Yang, Fang and Chen~\cite{YangFangChen}, we therefore use \emph{labeled rooted trees} as colors: the color of a vertex in an extension is a tree whose subtrees below the root are the colors of the corresponding base, truncated by one level.
Since only finitely many colors are allowed, these trees have bounded depth, so each step back to an earlier base
loses one level of information.
We overcome this by using that $F$ is small. 
We classify the vertices and pairs of $F$ by their colors up to a given depth. 
As the depth grows, this classification can only become finer, and since $F$ has at most $n+\binom n2$ vertices and pairs, this can happen at most $n+\binom n2$ times.
Hence, if the trees are deep enough, there is a depth at which looking one level deeper reveals nothing new. 
At this depth, the color of a vertex in an extension determines the classes of all vertices and pairs of its base.

Two further ingredients turn this into a $(k-\ell)$-layered coloring.
First, we assign an integer \emph{label} to every node of a tree, and the labels are chosen so that no label occurs twice along a root-to-leaf path.
We record the dependencies between bases and extensions in $F$ in an auxiliary digraph.
Following a directed cycle in this digraph would produce such a repeated label, so the digraph is acyclic, and a topological ordering of it yields the desired layer function.
Second, going beyond the construction of~\cite{YangFangChen}, our trees also record the colors of the pairs of a base, and the root of every new tree carries a \emph{tag}, which records the role of the vertex in its extension, or the positions of the pair in its edge. 
Together with the pair colors recorded in the trees, the tags yield the roles and a pair coloring satisfying~\ref{condition3} and~\ref{condition4}. 
For the details, see~\cref{sec:necessity}.

\paragraph{The embedding.}
To prove \cref{thm:sufficiency}, we embed the vertices of $F$ into $H$ layer by layer and, within each layer, role by role; that is, the vertices are processed in the lexicographic order of their vertex labels $(\lambda,\rho)$, and all vertices with the same vertex label are embedded simultaneously. 
By~\ref{condition1} and~\ref{condition2}, if $w$ lies in the maximum layer of an edge $e$ of $F$, then $w$ is the $(\ell+\rho(w))$-th vertex of $e$, and all vertices preceding $w$ in $e$ have smaller vertex labels and have therefore already been embedded.

Since the minimum $\ell$-degree condition only provides extensions of an $\ell$-set by $k-\ell$ vertices at once, whereas we add these $k-\ell$ vertices one at a time, we call an $(\ell+j)$-set \emph{good} if it lies in at least $2^{-j}\eps\binom{N-\ell-j}{k-\ell-j}$ edges of $H$. 
Every $\ell$-set is good, every good $k$-set is an edge, and an averaging argument shows that every good $(\ell+j)$-set with $j<k-\ell$ has linearly many extensions by one vertex to a good set.
Thus, our main task is to embed each new vertex $w$ so that, for every edge of $F$ whose maximum layer contains $w$, the image of the vertices of this edge up to $w$ is good.

The difficulty is that, if $w$ has role $j$, its image must extend \emph{simultaneously} all the $(\ell+j-1)$-sets that precede $w$ in these edges.
Each of these sets has linearly many good extensions, but these extensions might be pairwise disjoint, even when $\ell=k-1$. 
This is where conditions~\ref{condition3} and~\ref{condition4} are used.
By~\ref{condition3}, all these sets carry the same ordered pattern of vertex labels and pair colors, and by~\ref{condition4}, the color of the pair $vw$ determines the position of $v$, so that every vertex occupies
the same position in all of these sets containing it; \cref{rem:fixed-roles-necessary} shows that this fixed-position property is indispensable.

To exploit this structure, we postpone the choice of the images of the earlier vertices. 
We regard the vertices of $F$, together with the order $\sigma$, the vertex labels and the pair colors, as an \emph{ordered colored clique} (\cref{def:ordered-colored-clique}). 
Using the induction hypothesis, we do not embed the earlier vertices themselves, but a larger ordered colored clique $J^*$ that contains many copies of them, that is, many vertex sets with the same order, vertex labels and pair colors. 
Only when the vertices of the current role are embedded do we decide which of these copies to use. 
For this, we pick a vertex $z$ of $H$ uniformly at random, and we call a set in $J^*$ \emph{marked} if its image together with $z$ is good. 
Since good sets have linearly many good extensions, every relevant set is marked with probability bounded away from zero, but different sets need not be marked at the same time. 
We therefore look for one copy of the earlier vertices in $J^*$ such that, for every vertex $w$ of the current role, all sets required by $w$, namely the copies of the $(\ell+j-1)$-sets preceding $w$, are marked simultaneously with probability bounded away from zero. 
For such a copy, every $w$ has linearly many choices of $z$ that extend all its required sets to good sets, so the vertices of the current role can be embedded injectively.

Such a copy is provided by our selection theorem for ordered colored cliques (\cref{thm:selection}), whose proof combines the density Hales--Jewett theorem~\cite{FK-1991-JAM} with the ordered Ramsey theorem~\cite{AH-1978-JSL,NR-983-JCTA}.
It extends the random link arguments of Ding, Lamaison, Liu, Wang and Yang~\cite[Lemmas~4.3--4.4]{DLLWY-2025-JLMS}
for the codegree density of $3$-graphs, where the sets to be extended are pairs, to sets of varying size with more complicated intersections and to several vertices $w$ at once. 
For the details, see~\cref{sec:sufficient}.

\paragraph{Organization.}
The remainder of the paper is organized as follows.
In \cref{sec:necessity}, we give the random construction and prove \cref{thm:necessity}.
In \cref{sec:sufficient}, we prove the selection theorem for ordered colored cliques and use it to obtain \cref{thm:sufficiency}.
\cref{sec:applications} gives the proofs of \cref{thm:npcomplete,thm:cycle-minus-edge-degrees}.
Finally, in \cref{sec:conclusion}, we discuss some related interesting problems.

\section{The necessary direction}\label{sec:necessity}
In this section, we prove \cref{thm:necessity}, which gives the necessary direction of \cref{thm:main}.
Throughout this section, we fix integers $n\ge k\ge 2$ and $1\le\ell<k$, and we put $s=k-\ell$.
As outlined in \cref{sub:proof-overview}, we construct a random $k$-graph $H$ on $[N]$ in which every edge is the union of a base and an extension, and in which the colors of the vertices and pairs of an extension remember the colors of the vertices and pairs of its base.
The construction develops the labeled-tree method of Yang, Fang and Chen~\cite{YangFangChen}; going beyond~\cite{YangFangChen}, our trees also record the colors of the pairs of a base, and the root of every tree carries a tag.
We describe the construction in \cref{sec:construction}.
In \cref{sec:tree-degree}, we show that $H$ has positive normalized minimum $\ell$-degree with high probability, and in \cref{sec:tree-coloring}, we show that every subgraph of $H$ with at most $n$ vertices admits an $s$-layered coloring.

\subsection{The random construction}\label{sec:construction}
We set
\[ d=\ell+\binom{\ell}{2}, \qquad m=n+\binom{n}{2}, \qquad D=\sum_{i=0}^{2m}d^i.\]
Thus $d$ is the number of vertices and pairs of an $\ell$-set, and every $k$-graph with at most $n$ vertices has at most $m$ vertices and pairs in total.

In the following, we will first define two finite color sets, denoted by $C_v$ and $C_p$, for vertices and pairs, respectively. 
We next introduce an extension operation that prescribes new vertex and pair colors from the color pattern of a base $S_1$. 
We then color every vertex of $[N]$ independently and uniformly at random with a color from $C_v$, and every pair in $\binom{[N]}2$ independently and uniformly at random with a color from $C_p$. 
Finally, using these colorings and the extension operation, we declare certain $k$-sets to be edges.
The resulting random $k$-graph is the desired $H$.

\paragraph{The vertex and pair color sets.}
A rooted tree is a \emph{full ordered $d$-ary tree of depth $2m$} if every node of depth less than $2m$ has exactly $d$ children, which are linearly ordered, and every leaf has depth $2m$; here the root has depth $0$.
Such a tree has exactly $D = \sum_{i=0}^{2m}d^i$ nodes.
Every color in our construction is a full ordered $d$-ary tree of depth $2m$.
Every node is either a $V$-node or a $P$-node.
Each $V$-node is assigned one of the tags $a_1,\cdots,a_s$  whereas each $P$-node is assigned one of the tags $\{ b_{i,j}\}_{1\le i<j\le k, j>\ell}$.
In addition, every node is assigned an integer label from $[D]$. 
Thus, for $x, x'\in[D]$, we write
\[ (V,a_i,x) \qquad\text{and}\qquad (P,b_{i,j},x') \]
to denote the types of a $V$-node and a $P$-node, respectively.
Roughly speaking, a $V$-node describes a vertex, whose role in an extension will be recorded by its tag $a_i$, and a $P$-node describes a pair, whose positions in an edge will be recorded by its tag $b_{i,j}$.

The $d$ children of every nonleaf node are indexed, in order, by
\[ 1,\cdots,\ell, \qquad \{1,2\},\{1,3\},\cdots,\{\ell-1,\ell\},\]
where the pairs are listed in lexicographic order. 
We require that the child indexed by $i\in[\ell]$ is a $V$-node, that the child indexed by $\{i,j\}\in\binom{[\ell]}{2}$ is a $P$-node, and that no label occurs twice on a root-to-leaf path.

Let $C_v$ be the set of all such trees whose root is a $V$-node, and let $C_p$ be the set of all such trees whose root is a $P$-node.
We call the members of $C_v$ \emph{vertex-colors}, the members of $C_p$ \emph{pair-colors}, and the members of $C_v\cup C_p$ \emph{color trees}.
Thus, the type of the root determines whether a tree is a vertex-color or a pair-color.
Since a root-to-leaf path contains $2m+1$ nodes and $D\geq 2m+1$, both $C_v$ and $C_p$ are nonempty. Moreover, by computation we have
\begin{equation}
\label{eq:color-size}
|C_v|, |C_p| \le \left(D\left( \ell s + \binom{s}{2}\right)\right)^D.
\end{equation}
Thus, the sizes of both color sets depend only on $k,\ell,n$, and not on $N$.

\paragraph{The extension operation.}
For a color tree $T$ and an integer $0\leq r\leq 2m$, write $T|_r$ for the truncation of $T$ through depth $r$, retaining the type of every remaining node.
Then, we consider a tuple
\[ \mathbf T= \bigl( T_1,\cdots,T_\ell; (T_{i,j})_{1\leq i<j\leq\ell} \bigr)
 \in C_v^\ell\times C_p^{\binom{\ell}{2}}, \]
where the pair coordinates $T_{i,j}$ are listed in lexicographic order. 
We regard $\mathbf T$ as the \emph{color pattern} on an ordered $\ell$-set $(u_1, \cdots, u_\ell)$: the trees $T_i$ are the vertex-colors of $u_i$, while the trees $T_{i,j}$ are the pair-colors of $\{u_i, u_j\}$.

Take the truncations through depth $2m-1$,
\[ T_1|_{2m-1},\cdots,T_\ell|_{2m-1}, \qquad T_{1,2}|_{2m-1},\cdots,T_{\ell-1,\ell}|_{2m-1}, \]
and attach them, in this order, as the $d$ children of a new root.
These $d$ truncated trees contain altogether
\[ d\sum_{i=0}^{2m-1}d^i = \sum_{i=1}^{2m}d^i = D-1 \]
nodes. 
Hence, there is an integer in $[D]$ that does not occur as a label in any of these truncated trees. 
Let $\gamma(\mathbf T)$ be the least such integer, and we assign it as the label of the new root.

For each $i \in[s]$, let $\operatorname{Ext}_{i}(\mathbf T)$ be the tree obtained by taking the new root to have type $\bigl(V,a_i,\gamma(\mathbf T)\bigr)$.
Similarly, for every $1\leq i<j\leq k$ and $\ell < j$, let $\operatorname{Ext}_{i,j}(\mathbf T)$
be the tree obtained by taking the new root to have type 
$\bigl(P,b_{i,j},\gamma(\mathbf T)\bigr)$.
In both cases, the ordered children of the new root are the above depth-$(2m-1)$ truncations.
The choice of $\gamma(\mathbf T)$ ensures that these are valid members of $C_v$ and $C_p$, respectively. 
All the trees $\operatorname{Ext}_i(\mathbf T)$ and $\operatorname{Ext}_{i,j}(\mathbf T)$ have the same label $\gamma(\mathbf T)$ at the root and the same ordered child subtrees; they differ only in their root type.

\paragraph{The random $k$-graph.}
Independently and uniformly assign to every vertex of $[N]$ a vertex-color from $C_v$ and to every pair in $\binom{[N]}2$ a pair-color from $C_p$.
For a vertex $v$ and a pair $\{u, v\}$, denote their colors by $c(v)\in C_v$ and $c(u, v)\in C_p$, respectively.

Let $e\in\binom{[N]}{k}$, and consider a partition $e=S_1\cup S_2$ with $|S_1|=\ell$ and $|S_2|=s$.
Write
\[ S_1=\{u_1<\cdots<u_\ell\}, \qquad S_2=\{v_1<\cdots<v_s\}, \]
where the natural order on $[N]$ is used on $S_1$ and $S_2$ separately. 
We emphasize that, we do not require $ u_\ell < v_1$, and the vertices of $S_1$ and $S_2$ may be interlaced in the natural order on $[N]$.
Define the color pattern of $S_1$ by
\begin{equation} \label{eq:tree-input-pattern}
\mathbf T(S_1) = \bigl( c(u_1),\cdots,c(u_\ell); (c(u_i, u_j))_{1\leq i<j\leq\ell} \bigr),
\end{equation}
where the pair coordinates are listed in lexicographic order.

We say that the partition $e=S_1\cup S_2$ is \emph{compatible} with the coloring if the following three conditions hold:
\begin{enumerate}[(B1)]
\item\label{item:tree-compatible-vertices} for every $i\in[s]$, $c(v_i) = \operatorname{Ext}_{i}\bigl(\mathbf T(S_1)\bigr)$;
\item\label{item:tree-compatible-cross-pairs} for every $i \in [\ell]$, $j \in [s]$, $c(u_i,  v_j) = \operatorname{Ext}_{i, \ell+j}\bigl(\mathbf T(S_1)\bigr)$;
\item\label{item:tree-compatible-internal-pairs} for every $1 \le i < j \le s$, $c(v_i, v_j) = \operatorname{Ext}_{\ell + i, \ell+j}\bigl(\mathbf T(S_1)\bigr)$.
\end{enumerate}
If the partition $e=S_1\cup S_2$ is compatible, we call $S_1$ a \emph{base} of $e$ and $S_2$ an \emph{extension} of $S_1$.
Thus, the color pattern of $S_1$ determines the colors of the vertices of an extension, of the pairs between $S_1$ and the extension, and of the pairs inside the extension.
Moreover, if we list $S_1\cup S_2$ as $(x_1,\cdots,x_k)=(u_1,\cdots,u_\ell,v_1,\cdots,v_s)$, then the root tag of $c(x_{\ell+j})$ is $a_j$, which records the role $j$ of $x_{\ell+j}$, and, for $1\le i<j\le k$ with $j>\ell$, the root tag of $c(x_i,x_j)$ is $b_{i,j}$, which records the positions $i$ and $j$ of the pair $\{x_i, x_j\}$.

Finally, we define the random $k$-graph $H$ on vertex set $[N]$ by
\begin{equation} \label{eq:tree-edge-set}
E(H) = \left\{ e\in\binom{[N]}k:
 \begin{array}{c}
 \text{there exists a partition } e=S_1\cup S_2\\
 \text{that is compatible with the coloring}
 \end{array} \right\}.
\end{equation}

\subsection{The minimum $\ell$-degree}\label{sec:tree-degree}
We shall use the following Azuma--Hoeffding inequality from~\cite{JRT-2000-book}.

\begin{lemma}[Azuma-Hoeffding inequality]
\label{Azuma-Inequality}
Let $X_1, \cdots, X_t$ be independent random variables, with $X_i$ taking values in a set $\Lambda_i$ for $i \in [t]$. Assume that a function $f: \Lambda_1 \times \cdots \times \Lambda_t \to \mathbb{R}$ satisfies the following \emph{Lipschitz} condition for some numbers $\{c_i\}_{i \in [t]}$:
\begin{enumerate}[(L)]
\item If two vectors $\vec{x}, \vec{x}' \in \prod_{i=1}^{t} \Lambda_i$ differ only in the $i$th coordinate, then we have $|f(\vec{x}) - f(\vec{x}')| \le c_i$.
\end{enumerate}
Then, for any $\delta \ge 0$, the random variable $Y = f(X_1, \dots, X_t)$ satisfies, 
\[
\Pb \bigl[Y \le \mathbb{E}(Y) - \delta\bigr]
\le \exp\left(-\frac{\delta^2}{2\sum_{i=1}^{t} c_i^2}\right).
\]
\end{lemma}

\begin{lemma}\label{lem:tree-degree}
Let $\eps=\frac12\,|C_v|^{-s}\,|C_p|^{-\ell s-\binom{s}{2}}$, which is a positive constant depending only on $k$, $\ell$ and $n$.
Then, we have
\[
 \Pb\left[\delta_\ell(H)\ge\eps\binom{N-\ell}{k-\ell}\right]\longrightarrow1\qquad\text{as }N\to\infty.
\]
\end{lemma}

\begin{proof}
Fix $S_1\in\binom{[N]}\ell$, and let $Y_{S_1}$ be the number of $S_2 \in \binom{[N]\setminus S_1}s$ for which $S_1\cup S_2$ is a compatible partition.
Thus, we have $Y_{S_1} \le d_H(S_1)$.
Conditioned on the color pattern of $S_1$, the compatibility \ref{item:tree-compatible-vertices}--\ref{item:tree-compatible-internal-pairs} shows that, 
\[ \Pb[S_1\cup S_2 \text{ is a compatible partition} \mid \mathbf T(S_1)] = 2\eps, \qquad \E[Y_{S_1} \mid \mathbf T(S_1)] = 2\eps\binom{N-\ell}{s}. \]

Let $S_1=\{u_1<\cdots<u_\ell\}$. For each $v\in[N]\setminus S_1$, let $X_v$ be the random variable that consists of the vertex-color of $v$, the pair-colors of all pairs $\{u_i, v\}$ for $i \in [\ell]$, and the pair-colors of all pairs $\{u, v\}$ with $u\in[N]\setminus S_1$ and $u<v$.
Then for each fixed color pattern $\mathbf T(S_1)$, $X_v$ is independent for all $v \in [N]\setminus S_1$, since each remaining color occurs in exactly one of them. 
Moreover, changing $X_v$ can affect the compatibility of $S_1\cup S_2$ only when $v\in S_2$.
Thus, changing one $X_v$ changes $Y_{S_1}$ by at most $\binom{N-\ell-1}{s-1}$.
Hence, by \cref{Azuma-Inequality}, we have
\[ \Pb\!\left[ Y_{S_1} < \eps\binom{N-\ell}{s} \middle| \mathbf{T}(S_1) \right] \leq
 \exp\!\left( -\frac{\eps^2\binom{N-\ell}{s}^{\!2}} {2(N-\ell)\binom{N-\ell-1}{s-1}^{\!2}}
 \right) =\exp\!\left(-\frac{\eps^2(N-\ell)}{2s^2}\right). \]
The bound is uniform over $\mathbf{T}(S_1)$, thus it also holds without conditioning by the law of total probability.
Thus, taking a union bound over all $S_1\in\binom{[N]}\ell$, we obtain
\[ \Pb\!\left[ \delta_\ell(H)\geq \eps\binom{N-\ell}{s} \right] \geq
 1-\binom N\ell \exp\!\left(-\frac{\eps^2(N-\ell)}{2s^2}\right). \]
The right-hand side tends to one as $N\to\infty$. Therefore, with high probability, we have
\begin{equation}
\label{eq:tree-codegree}
\delta_\ell(H)\geq\eps\binom{N-\ell}{k-\ell}. 
\end{equation}
\end{proof}

\subsection{Layered colorings of small subgraphs}\label{sec:tree-coloring}
It remains to show that every small subgraph of $H$ admits an $s$-layered coloring.
In contrast to \cref{lem:tree-degree}, this holds for every outcome of the random coloring.

\begin{lemma}\label{lem:tree-coloring}
For every outcome of the random coloring, every subgraph of $H$ with at most $n$ vertices admits an $s$-layered coloring.
\end{lemma}

We first deduce \cref{thm:necessity} from \cref{lem:tree-degree,lem:tree-coloring}.

\begin{proof}[Proof of \cref{thm:necessity}]
Let $\eps>0$ be given by~\cref{lem:tree-degree}.
By \cref{lem:tree-degree}, for every sufficiently large $N$, there is an outcome of the random coloring for which $\delta_\ell(H)\ge\eps\binom{N-\ell}{k-\ell}$.
By \cref{lem:tree-coloring}, every subgraph of this $H$ with at most $n$ vertices admits a $(k-\ell)$-layered coloring.
\end{proof}

\begin{proof}[Proof of \cref{lem:tree-coloring}]
Let $F\subseteq H$ be a subgraph with at most $n$ vertices.
We may assume that $V(F)\ne\emptyset$.
We will construct an $s$-layered coloring of $F$ in four steps.

\paragraph{Step 1: A stable depth.}
For each $0\le i \le 2m$, let $\mathcal Q_i^v$ and $\mathcal Q_i^p$ be the partitions of $V(F)$ and $\partial_2F$, respectively, determined by:
\[ \begin{aligned}
 u,v\text{ lie in the same class of }\mathcal Q_i^v &\quad\Longleftrightarrow\quad c(u)|_i=c(v)|_i,\\
 \{u, v\}, \{u', v'\}\text{ lie in the same class of }\mathcal Q_i^p &\quad\Longleftrightarrow\quad c(u, v)|_i=c(u', v')|_i.
\end{aligned} \]
We then put $\mathcal Q_i:=\mathcal Q_i^v\cup\mathcal Q_i^p$, viewed as a partition of $V(F)\cup\partial_2F$.
As $i$ increases, these partitions successively refine one another, and each of them has
at most $|V(F)|+|\partial_2F| \le m$ classes. Hence the $m$ successive refinements from $\mathcal Q_m$ to $\mathcal Q_{2m}$ cannot all be strict. 
We may therefore fix
\begin{equation}\label{eq:tree-stabilization}
 h\in\{m+1,\cdots,2m\} \quad\text{such that}\quad \mathcal Q_h=\mathcal Q_{h-1}.
\end{equation}
In particular, $h>n$, and the $\mathcal Q_h$-class of a vertex or pair is uniquely determined by its $\mathcal Q_{h-1}$-class. 
Equivalently, whenever $x, x'$ are either both vertices or both pairs in $\partial_2F$, we have
\[ c(x)|_{h-1}=c(x')|_{h-1} \quad\Longrightarrow\quad c(x)|_h=c(x')|_h. \]

\paragraph{Step 2: Reduced color trees.}
For each $v\in V(F)$, denote the type of the root of $c(v)|_h$ as $(V,a_{\tau(v)},\eta(v))$, where $\tau(v)\in[s]$ and $\eta(v)\in[D]$, and let $T_1(v),\cdots,T_d(v)$ be its ordered child subtrees.
Then, we define the \emph{reduced color tree} of $v$ by
\[ \tilde c(v) := \bigl(\eta(v);T_1(v),\cdots,T_d(v)\bigr), \]
which is obtained from $c(v)|_h$ by deleting the root tag $a_{\tau(v)}$.
Let $\mathcal R$ be the partition of $V(F)$ into classes of equal reduced color trees, and let $R(v)$ denote the class containing $v$.

For every edge $e\in E(F)$, fix a compatible partition $e=S_1^e\cup S_2^e$,
and write 
\[ S_1^e=\{u_1^e<\cdots<u_\ell^e\}, \qquad S_2^e=\{v_1^e<\cdots<v_s^e\}. \]
By \ref{item:tree-compatible-vertices}, the vertices $v_1^e,\cdots,v_s^e$ have the same reduced color tree. 
Let $R_e$ be their common class in $\mathcal R$. Moreover,
\begin{equation}\label{eq:rho-on-Be}
 \tau(v_j^e)=j \qquad\text{for every }j\in[s].
\end{equation}
For each $e\in E(F)$, we set $x_i^e:=u_i^e$ for $i\in[\ell]$ and $x_{\ell+j}^e:=v_j^e$ for $j\in[s]$ for convenience.

\begin{claim}\label{clm:edge-pattern}
For every $e \in E(F)$, and every $1\le i<j\le k$, $j>\ell$, the pairs $\{x_i^e, x_j^e\}$ lie in pairwise distinct classes of $\mathcal Q_h^p$. Furthermore, let $e, f \in E(F)$, if $R_e=R_f$, then we have
\begin{itemize}
\item for every $i \in [k]$, the vertices $x_i^e$ and $x_i^f$ lie in the same class of $\mathcal Q_h^v$;
\item for every $1\le i<j\le k$, the pairs $\{x_i^e, x_j^e\}$ and $\{x_i^f, x_j^f\}$ lie in the same class of $\mathcal Q_h^p$.
\end{itemize}
\end{claim}

{\renewcommand{\qedsymbol}{\textcolor{black}{$\blacksquare$}}
\begin{proof}[Proof of Claim]
Let $\widetilde T_e$ denote the reduced color tree common to the vertices of $S_2^e$, and let $\eta_e$ be its root label. 
By compatibility, for every $1\le i<j\le k$ with $j>\ell$, the depth-$h$ truncation $c(x_i^e, x_j^e)|_h$ is obtained from $\widetilde T_e$ by giving the root type $(P,b_{i,j},\eta_e)$. 
These root tags are pairwise distinct, so the corresponding pairs lie in pairwise distinct classes of $\mathcal Q_h^p$.

Now let $e,f\in E(F)$ satisfy $R_e=R_f$. 
Then $\widetilde T_e=\widetilde T_f$. 
Comparing the ordered child subtrees gives $c(u_i^e)|_{h-1}=c(u_i^f)|_{h-1}$ for every $i\in[\ell]$ and $c(u_i^e, u_j^e)|_{h-1} = c(u_i^f, u_j^f)|_{h-1}$ for every $1\le i<j\le\ell$.
By~\eqref{eq:tree-stabilization}, the corresponding vertices and pairs lie in the same classes of $\mathcal Q_h^v$ and $\mathcal Q_h^p$, respectively.

For each $j\in[s]$, the two trees $c(x_{\ell+j}^e)|_h$ and $c(x_{\ell+j}^f)|_h$ are obtained from the common reduced color tree by giving the root the same $V$-type with tag $a_j$. 
They are therefore equal. 
Likewise, for every $1\le i<j\le k$ with $j>\ell$, the trees $c(x_i^e, x_j^e)|_h$ and $c(x_i^f, x_j^f)|_h$ are obtained from the common reduced color tree by giving the root the same $P$-type with tag $b_{i,j}$, and hence are equal. 
This proves both assertions.
\end{proof}}

\paragraph{Step 3: The dependency digraph.}
Now we define an auxiliary digraph $\Gamma$ with vertex set $\mathcal R$ by adding, for every $e\in E(F)$ and every $u\in S_1^e$, the arc $R_e\rightarrow R(u)$.
Then we have the following structural property for $\Gamma$.

\begin{claim}\label{clm:dependency-acyclic}
The digraph $\Gamma$ is acyclic.
\end{claim}

{\renewcommand{\qedsymbol}{\textcolor{black}{$\blacksquare$}}
\begin{proof}[Proof of Claim]
Suppose to the contrary that
\[ R_0\longrightarrow R_1\longrightarrow\cdots \longrightarrow R_{t-1}\longrightarrow R_0 \]
is a shortest directed cycle. 
Its vertices are distinct, and we have $t\le |\mathcal R|\le |V(F)|\le n<h$.
For each $j\in\{0,\cdots,t-1\}$, choose an edge $e_j$ and a vertex $w_{j+1}\in S_1^{e_j}$ witnessing the arc $R_j\to R_{j+1}$, with subscripts taken modulo $t$. Thus $R_{e_j}=R_j$,
$R(w_{j+1})=R_{j+1}$, and $w_t=w_0$. 
Let $r_j\in[\ell]$ be the unique index such that $w_{j+1}=u_{r_j}^{e_j}$.
Since $R(w_j)=R_j=R_{e_j}$, the $r_j$-th child subtree of $c(w_j)|_h$ is $c(w_{j+1})|_{h-1}$.

It follows inductively that, after starting at the root of $c(w_0)|_h$ and following the child coordinates $r_0,\cdots,r_{j-1}$, we reach the subtree $c(w_j)|_{h-j}$. 
After $t$ steps, we therefore reach the subtree
\[ c(w_t)|_{h-t}=c(w_0)|_{h-t}. \]
Its root is a proper descendant of the root of $c(w_0)|_h$, but the two roots have the same integer label. 
This contradicts the defining requirement that no label occurs twice on a root-to-leaf path.
\end{proof}}

\paragraph{Step 4: The layered coloring.}
Let $q=|\mathcal R|$. 
By \cref{clm:dependency-acyclic}, the classes in $\mathcal R$ can be listed as $R_{i_1},\cdots,R_{i_q}$, so that every arc of $\Gamma$ points from a class appearing later in the
list to one appearing earlier; that is,
\[ R_{i_j}\longrightarrow R_{i_{j'}} \quad\Longrightarrow\quad j > j'. \]
Define $\Lambda(R_{i_j}):=j$ for every $j\in[q]$.
Then, whenever $R\to R'$ is an arc of $\Gamma$, we have $\Lambda(R')<\Lambda(R)$.
In particular, for every $e\in E(F)$ and every $u\in S_1^e$, we have
\begin{equation}\label{eq:base-below-extension}
 \Lambda(R(u))<\Lambda(R_e).
\end{equation}

Now, we define
\[ \lambda(v):=\Lambda(R(v)), \qquad \rho(v):=\tau(v) \qquad\text{for every }v\in V(F). \]
Let $\mathcal C$ be the set of classes of $\mathcal Q_h^p$, and set $\chi(x, y)$ by its $\mathcal Q_h^p$ class for every $\{x, y\} \in\partial_2F$.
Finally, order $V(F)$ lexicographically by $(\lambda(v),\rho(v),v)$, where the last coordinate is the natural order inherited from $[N]$, and let $\sigma:V(F)\to[|V(F)|]$ be the resulting order-preserving bijection.

\medskip
We now verify that $(\sigma,\lambda,\rho,\chi)$ is an $s$-layered coloring. Condition~\ref{condition1} follows immediately from the definition of $\sigma$.

Fix $e\in E(F)$. By~\eqref{eq:base-below-extension}, every vertex of $S_1^e$ has smaller layer than every vertex of $S_2^e$.
All vertices of $S_2^e$ have layer $\Lambda(R_e)$, and by \eqref{eq:rho-on-Be}, occur in the order $v_1^e,\cdots,v_s^e$. 
Hence, condition~\ref{condition2} holds.

Now let $e,f\in E(F)$ have the same maximum layer. 
By above analysis, their maximum layers are $\Lambda(R_e)$ and $\Lambda(R_f)$, so $R_e=R_f$. 
\cref{clm:edge-pattern} implies that corresponding vertices and pairs in the two tuples associated with $e$ and $f$ lie in the same $\mathcal Q_h^v$ and $\mathcal Q_h^p$ classes, respectively.
Equality of the vertex classes gives equality of both the reduced-tree classes and the root tags, so corresponding vertices have the same $(\lambda,\rho)$-labels; equality of the pair classes gives the same $\chi$-color.

Within $S_1^e$ and $S_1^f$, the $\sigma$-order is obtained by sorting the respective natural-order lists according to $(\lambda,\rho)$. 
The two lists have the same sequence of $(\lambda,\rho)$-labels, so the same permutation orders both of them.
The vertices of $S_2^e$ and $S_2^f$ are already in $\sigma$-order by \eqref{eq:rho-on-Be}. 
This proves condition~\ref{condition3}.

Finally, the pairs whose later vertex in $\sigma$-order is among the last $s$ vertices of an edge are exactly the pairs meeting its set $S_2^e$.
Their $\chi$-colors are pairwise distinct by \cref{clm:edge-pattern}, proving condition~\ref{condition4}. 
Thus $F$ admits an $s$-layered coloring.
\end{proof}

The proof of \cref{thm:necessity} also yields an explicit lower bound for positive $\ell$-degree Tur\'an densities in terms of the order of the forbidden $k$-graph.
Let $k>\ell\ge2$ be fixed, and let $F$ be a $k$-graph on at most $n$ vertices with $\pi_\ell(F)>0$.
By \cref{thm:sufficiency}, $F$ admits no $(k-\ell)$-layered coloring, so all host $k$-graphs given by \cref{thm:necessity} are $F$-free, and hence $\pi_\ell(F)\ge\eps$ with $\eps$ as in~\cref{lem:tree-degree}.
Since $m=n+\binom{n}{2}$, we have $D=\sum_{i=0}^{2m}d^i=\exp\bigl(O_{k,\ell}(n^2)\bigr)$, and by~\eqref{eq:color-size}, both $\log|C_v|$ and $\log|C_p|$ are $O_{k,\ell}(D\log D)$.
Substituting these bounds into $\eps=\frac12\,|C_v|^{-s}\,|C_p|^{-\ell s-\binom{s}{2}}$, we obtain a constant $C=C(k,\ell)>0$ such that every $k$-graph $F$ on at most $n$ vertices satisfies
\begin{equation}\label{eq:positive-density-gap}
 \pi_\ell(F)>0\quad\Longrightarrow\quad\pi_\ell(F)\ge\exp\bigl(-\exp(Cn^2)\bigr).
\end{equation}

Consequently, although zero is an accumulation point of the $\ell$-degree Tur\'an densities of $k$-graphs~\cite{PS-2026-BLMS,ADL+26}, a $k$-graph with few vertices cannot have a very small positive $\ell$-degree Tur\'an density.

\section{The sufficient direction}
\label{sec:sufficient}
In this section, we prove \cref{thm:sufficiency}.
Recall from the proof overview that we will embed the vertices of $F$ layer by layer and, within each layer, role by role, and that the image of a new vertex $w$ has to extend \emph{simultaneously} all the good sets formed by the images of the vertices preceding $w$ in the edges whose maximum layer contains $w$.
Each of these good sets has linearly many good extensions, but these extensions might be pairwise disjoint.
In \cref{sec:selection}, we prove a selection theorem for ordered colored cliques, which allows us to postpone the choice of the images of the earlier vertices until such a common extension is available.
In \cref{sec:embedding}, we use it to prove \cref{thm:sufficiency}.

\subsection{The selection theorem for ordered colored cliques}
\label{sec:selection}
\begin{definition}[Ordered colored clique]
\label{def:ordered-colored-clique}
Let $\mathcal C_V$ and $\mathcal C_E$ be finite nonempty sets of colors.
An \emph{ordered colored clique} $J$ is a finite complete graph equipped with an order $\prec$ on $V(J)$, a vertex coloring
$c: V(J)\to\mathcal C_V$, and an edge coloring $\chi:\binom{V(J)}2\to\mathcal C_E$.
An \emph{embedding} of an ordered colored clique $J$ into $J'$ is an order-preserving injection $\phi:V(J)\to V(J')$ that preserves all vertex colors
and edge colors. We write $J\cong J'$ if there is a bijective embedding from $J$ to $J'$.
\end{definition}

Note that neither the vertex coloring nor the edge coloring is required to be proper.
When we consider several ordered colored cliques, we use subscripts to distinguish their orders and colorings; for example, we write $\prec_J$, $c_J$ and $\chi_J$ for the order, the vertex coloring and the edge coloring of $J$.
For $A\subseteq V(J)$, let $J[A]$ denote the ordered colored clique induced by $A$, with the order and both colorings inherited from $J$.
A \emph{copy} of an ordered colored clique $R$ in $J$ is an induced clique $J[A]$ with $R \cong J[A]$, and each such copy determines a unique embedding of $R$ into $J$.
For simplicity, we also call the set $A$ itself a copy of $R$ in $J$.

Let $L$ be an $r$-graph equipped with an order on its vertex set, a vertex coloring, and a coloring of its $2$-shadow.
Then, each edge $e\in E(L)$ determines an ordered colored clique on $r$ vertices: its vertex set is $e$, and its order, vertex coloring, and edge coloring are inherited from $L$.
Throughout this section, we freely identify each hyperedge with its associated ordered colored clique. 
Thus, for an ordered colored clique $R$ on $r$ vertices, we write $e\cong R$ if the clique associated with $e$ is isomorphic to $R$.

For an embedding $\phi:J\to J'$ and a set $A\subseteq V(J)$, write $\phi(A):=\{\phi(v):v\in A\}$.
If $L$ is an $r$-graph with $V(L)\subseteq V(J)$, its image $\phi(L)$ is the $r$-graph with vertex set $\phi(V(L))$ and edge set
\[ E(\phi(L)):=\{\phi(e):e\in E(L)\}. \]
For an $r$-graph $L'$, we write $\phi(L)\subseteq L'$ if $E(\phi(L))\subseteq E(L')$.

Let $L$ be an $r$-graph whose vertex set is ordered by $\prec$.
When an edge of $L$ is listed in increasing order of $\prec$, each of its vertices occupies a \emph{position} in $[r]$.
We say that $\prec$ is \emph{$1$-vanishing} for $L$ if every vertex occupies the same position in all edges of $L$ containing it.
Equivalently, there is a map $\theta \colon V(L)\to[r]$ such that $\theta(v_i)=i$ for every edge $\{v_1,\cdots,v_r\}$ of $L$ with $v_1\prec\cdots\prec v_r$; we say that such a map $\theta$ \emph{witnesses} that $\prec$ is $1$-vanishing for $L$.

The following selection theorem is the main result of this subsection.
It extends the random link arguments of Ding, Lamaison, Liu, Wang and Yang~\cite[Lemmas~4.3--4.4]{DLLWY-2025-JLMS} for the codegree density of $3$-graphs, where the sets to be extended are pairs, to $r$-sets with more complicated intersection patterns and to several $r$-graphs at once.
Roughly speaking, it asserts that, for every random $r$-graph $L^*$ in which every $r$-set appears with probability bounded away from zero, there is a single copy of $J$ in a suitable larger ordered colored clique $J^*$ on which each of the prescribed $r$-graphs $L_1,\cdots,L_t$ appears entirely in $L^*$ with probability bounded away from zero.
We stress that the edges of $L^*$ need not be independent.

Recall that the \emph{link} of a vertex $x$ in an $(r+1)$-graph $G$ is the $r$-graph on $V(G)\setminus\{x\}$ whose edges are the sets $e\setminus\{x\}$ with $x\in e\in E(G)$.
In \cref{sec:embedding}, when the vertices $w$ of the current role, say of role $j$, are embedded, we have $r=\ell+j-1$, and the $r$-graphs $L_1,\cdots,L_t$ will be the links of these vertices in the $(r+1)$-graph formed by all $(r+1)$-sets with the same order, vertex labels and pair colors as the first $r+1$ vertices of an edge of $F$ whose maximum layer contains $w$.
Thus, the link of $w$ consists of the $r$-sets whose images the image of $w$ is required to extend to good sets.
Moreover, $L^*$ will be formed by the marked sets, that is, the sets whose images lie in the link of a uniformly random vertex $z$ of the host $k$-graph in the $(r+1)$-graph of good sets.

\begin{theorem}
\label{thm:selection}
Let $r,t\ge1$ be integers, $J$ be an ordered colored clique, and $R$ be an ordered colored clique on $[r]$ with its natural order.
Let $L_1,\cdots,L_t$ be $r$-graphs on $V(J)$, with the order, vertex colors, and $2$-shadow colors inherited from $J$.
Assume that, for each $i\in[t]$, the order $\prec_J$ is $1$-vanishing for $L_i$ and $R \cong e$ for every $e\in E(L_i)$.
Then for every $\eta\in(0,1]$, there exist an ordered colored clique $J^*$ and a constant $\delta>0$ with the following property.
If $L^*$ is any random $r$-graph on $V(J^*)$ satisfying
\[ \Pb\bigl[S\in E(L^*)\bigr]\ge\eta \qquad \text{for every }S\in\binom{V(J^*)}r, \]
then there exists an embedding $\phi:J\to J^*$ such that
\[ \Pb\bigl[\phi(L_i)\subseteq L^*\bigr]\ge\delta \qquad(i\in[t]). \]
Moreover, every vertex color and every edge color used in $J^*$ occurs in $J$.
\end{theorem}

Note that $J^*$ and $\delta$ do not depend on $L^*$, whereas the embedding $\phi$ may depend on the distribution of $L^*$.
The $1$-vanishing assumption in \cref{thm:selection} is the fixed-position property discussed in the proof overview, and the following remark shows that it cannot be dropped.

\begin{remark}\label{rem:fixed-roles-necessary}
The assumption that $\prec_J$ is $1$-vanishing for every $L_i$ is necessary in \cref{thm:selection}, even for $t=1$.
Indeed, suppose that some vertex $v$ occupies different positions in two edges $e$ and $f$ of $L_1$, and let $J^*$ be an arbitrary ordered colored clique.
Label the vertices of $J^*$ independently and uniformly at random from $[r]$, and let $L^*$ be the random $r$-graph whose edges are the $r$-sets whose vertices, listed in increasing order, have labels $1,\cdots,r$.
Then every $r$-set is an edge of $L^*$ with probability $r^{-r}$.
For every embedding $\phi$ of $J$ into $J^*$, the vertex $\phi(v)$ occupies different positions in $\phi(e)$ and $\phi(f)$, so $\phi(e),\phi(f)\in E(L^*)$ would require two different labels on $\phi(v)$.
Hence, we have $\Pb[\phi(L_1)\subseteq L^*]=0$ for every embedding $\phi$, and the conclusion of \cref{thm:selection} fails for $\eta=r^{-r}$.
\end{remark}

We now collect the tools for the proof of \cref{thm:selection}.
We shall use the following form of the ordered Ramsey theorem, which is a direct consequence of the Ramsey theorem for ordered structures of Abramson and Harrington~\cite{AH-1978-JSL} and of Ne\v{s}et\v{r}il and R\"odl~\cite{NR-983-JCTA}.
\begin{lemma}[Ordered Ramsey theorem {\cite[Theorem~2.2]{AH-1978-JSL}}]\label{lem:ramsey}
Let $n$ be a positive integer, $\mathcal C_V$ and $\mathcal C_E$ be finite nonempty sets of colors, $J_1$ and $J_2$ be two ordered colored cliques with vertex colors in $\mathcal C_V$ and edge colors in $\mathcal C_E$.
There exists an ordered colored clique $J^*$ with vertex colors in $\mathcal C_V$ and edge colors in $\mathcal C_E$ such that, for every function 
\[ \kappa: \{S\subseteq V(J^*):J^*[S]\cong J_1\}\to [n], \]
there are a set $U \subseteq V(J^*)$ and a color $i \in[n]$ such that $J^*[U]\cong J_2$ and
\[ \kappa(S)= i \qquad \text{for every }S\subseteq  U \text{ with }J^*[S]\cong J_1. \]
\end{lemma}

We also need the density Hales--Jewett theorem~\cite{FK-1991-JAM} to find a combinatorial line.
We first recall the definition of a combinatorial line and then state the theorem presented in~\cite{Pol-2012-Ann}.

\begin{definition}[Combinatorial line]
\label{def:combinatorial-line}
Let $A$ be a finite nonempty set and $m$ be a positive integer.
Choose a nonempty set $I\subseteq[m]$ and elements $b_i \in A$ for each $i\in[m]\setminus I$.
For each $a \in A$, define the vector
$\vec{w}(a)=(w_1,\cdots,w_m)\in A^m$ by
\[
 w_i=
 \begin{cases}
  a,   & i\in I,\\
  b_i, & i\in[m]\setminus I.
 \end{cases}
\]
Then the set $\mathcal L(I, \{b_i\}_{i \in [m]\setminus I}):=\{\vec w(a): a\in A\}$
is called a \emph{combinatorial line} in $A^m$.
The coordinates in $I$ are called the \emph{variable coordinates},
and those in $[m]\setminus I$ are called the \emph{fixed
coordinates}.
\end{definition}

\begin{lemma}[Density Hales--Jewett theorem {\cite[Theorem~1.4]{Pol-2012-Ann}}]
\label{thm:dhj}
For every positive integer $n$ and every $\eps \in(0,1]$, there exists a positive integer $m$ with the following 
property.
For any set $A$ of size $n$, every subset $B \subseteq A^m$ satisfying $|B| \ge \eps n^m$ contains a combinatorial line.
\end{lemma}

For the sake of convenience, we introduce the following notion.
\begin{definition}[Distribution property]\label{def:distribution-property}
Let $J$ be an ordered colored clique and let $L$ be an $r$-graph on $V(J)$.
We say that $(J,L)$ has the \emph{distribution property} if, for every $\eta\in(0,1]$, there exist an ordered colored clique $J^*$, all of whose vertex colors and edge colors occur in $J$, and a constant $\delta>0$ such that every random $r$-graph $L^*$ on $V(J^*)$ with $\Pb[S\in E(L^*)]\ge\eta$ for every $S\in\binom{V(J^*)}{r}$ admits an embedding $\phi$ of $J$ into $J^*$ with $\Pb[\phi(L)\subseteq L^*]\ge\delta$.
In this case, we say that $J^*$ and $\delta$ \emph{witness} the distribution property of $(J,L)$ for $\eta$.
\end{definition}

The proof of~\cref{thm:selection} will be divided into the following four steps.
\begin{enumerate}[label=\textup{Step~\arabic*.},leftmargin=*]
\item
We first consider a single $r$-graph $L$ on $V(J)$ with no
isolated vertices. Suppose that, in the given order $\prec_{J}$,
its vertices can be partitioned into  consecutive blocks $V_1,\cdots,V_r$, with every edge of $L$ meeting each block once. We use \cref{thm:dhj} to prove
the distribution property for $(J,L)$ in this case
(\cref{lem:distribution-intervals}).

\item
Next, we replace an interval of $J$ by two consecutive copies of it, keeping the vertices outside the interval fixed, and we replace $L$ by the union of the two resulting copies of $L$.
Using the ordered Ramsey theorem, we show that this operation preserves the distribution property
(\cref{lem:distribution-duplication}).

\item
We then complete the proof for a single $r$-graph $L$ (\cref{lem:distribution-single}).

\item
Finally, we use \cref{lem:ramsey} again to complete the proof of~\cref{thm:selection}.
\end{enumerate}

\begin{lemma}\label{lem:distribution-intervals}
Let $J$ be an ordered colored clique, let $R$ be an ordered colored clique on $[r]$ with its natural order, and let $L$ be an $r$-graph on $V(J)$ with at least one edge and no isolated vertices such that $e\cong R$ for every $e\in E(L)$.
Suppose that there is a map $\theta\colon V(L)\to[r]$ witnessing that $\prec_J$ is $1$-vanishing for $L$ such that the sets $V_i=\theta^{-1}(i)$, $i\in[r]$, are consecutive intervals of $\prec_J$ appearing in the order $V_1,\cdots,V_r$.
Then $(J,L)$ has the distribution property.
\end{lemma}

\begin{proof}
Fix $\eta\in(0,1]$, and put $A=E(L)$.
By~\cref{thm:dhj}, applied with $n=|A|$ and with $\eta/2$ in place of $\eps$, choose $m_1$ such that every subset of $A^{m_1}$ of size at least $\frac{\eta}{2}|A|^{m_1}$ contains a combinatorial line.

We first construct the ordered colored clique $J^*$ with consecutive parts $U_i=V_i^{m_1}$, $i\in[r]$, each ordered
lexicographically using $\prec_J$. 
Since $L$ has no isolated vertices and every edge of $L$ is isomorphic to $R$, every vertex in $V_i$ has color $c_R(i)$. 
Thus, we give every vertex of $U_i$ the color $c_R(i)$.
Next, we define the edge colors of $J^*$ as follows. 
For two distinct vertices $\vec u=(u_1,\cdots,u_{m_1})$ and $\vec v=(v_1,\cdots,v_{m_1})$ in the same part, let $j$ be the
first coordinate for which $u_j\ne v_j$, and set $\chi_{J^*}(\vec u,\vec v) =\chi_J(u_j,v_j)$.
For two vertices $\vec u\in U_{i_1}$ and $\vec v\in U_{i_2}$ with $i_1 < i_2$, if there is a coordinate $j$ such that $\chi_J(u_j,v_j)\ne\chi_R(i_1, i_2)$, let $j'$ be the first such coordinate and set $\chi_{J^*}(\vec u,\vec v) =\chi_J(u_{j'},v_{j'})$.
If no such coordinate exists, set $\chi_{J^*}(\vec u,\vec v) =\chi_R(i_1,i_2)$.
Since $L$ has at least one edge and every edge of $L$ is isomorphic to $R$, all colors of $R$ occur in $J$; hence all vertex colors and edge colors of $J^*$ occur in $J$.

For each $e\in E(L)$ and $i\in[r]$, let $x_i(e)$ denote the unique vertex of $e$ in $V_i$, which is the $i$-th vertex of $e$. 
For every $\vec w=(e_1,\cdots,e_{m_1})\in A^{m_1}$, define 
\begin{equation}
\label{eq:S-func}
S(\vec w):= \bigl\{(x_i(e_1),\cdots,x_i(e_{m_1})):i\in[r]\bigr\}. 
\end{equation}
Thus, $S(\vec w)$ has exactly one vertex in each part $U_i$.
Since every $e_j$ is isomorphic to $R$, the definition of the colors of $J^*$ gives $J^*[S(\vec w)]\cong R$.

Let $L^*$ be a random $r$-graph on $V(J^*)$ satisfying $\Pb[S\in E(L^*)]\ge\eta$ for every $S\in\binom{V(J^*)}r$,
and put
\[ S_L:=\{\vec w\in A^{m_1}:S(\vec w)\in E(L^*)\}. \]
Then, by linearity of expectation, we have $\E[|S_L|]\ge\eta |A|^{m_1}$ and $0\le|S_L|\le |A|^{m_1}$.
Consequently, we have $\Pb\left[|S_L|\ge\frac{\eta}{2}|A|^{m_1}\right] \ge\frac{\eta}{2}$.
By the choice of $m_1$, whenever $|S_L|\ge(\eta/2)|A|^{m_1}$, the set $S_L$ contains a
combinatorial line. 
Hence
\[ \Pb\bigl[S_L\text{ contains a combinatorial line}\bigr] \ge\frac{\eta}{2}.
\]
Since there are at most $(|A|+1)^{m_1}$ combinatorial lines in $A^{m_1}$, there is a fixed combinatorial line $\mathcal L=\mathcal L(I,\{b_j\}_{j\in[m_1]\setminus I})$
such that
\begin{equation}
\label{eq:fix-comb-line}
\Pb[\mathcal L\subseteq S_L] \ge\frac{\eta}{2(|A|+1)^{m_1}} =:\delta_1>0.  
\end{equation}
Here $\emptyset\ne I\subseteq[m_1]$ is the set of variable coordinates, and $b_j\in A$ is the fixed entry at coordinate
$j\notin I$.

We now define a map $\phi:V(J)\to V(J^*)$.
For $v\in V_i$, let $\phi(v)\in U_i$ be the vector whose coordinates are given by
\begin{equation}
\label{eq:def-phi}
(\phi(v))_j=
 \begin{cases}
 v, & j\in I,\\
 x_i(b_j), & j\in[m_1]\setminus I.
 \end{cases}
\end{equation}
Next, we show that $\phi$ is an embedding of $J$ into $J^*$.
Since $\phi$ maps each $V_i$ into $U_i$, it preserves the vertex colors.
For distinct $u,v\in V_i$, the vectors $\phi(u)$ and $\phi(v)$ agree in every fixed coordinate, and since $I\ne\emptyset$, they first differ at the first variable coordinate, where their entries are $u$ and $v$.
Hence $\phi$ preserves the order within each $V_i$, and since $U_1,\cdots,U_r$ appear in the same order as $V_1,\cdots,V_r$, it preserves the vertex order.
To check that $\phi$ preserves edge colors, first take $u\in V_{i_1}$ and $v\in V_{i_2}$ with $i_1<i_2$. 
For every fixed coordinate $j \notin I$, the pair $\{x_{i_1}(b_j),x_{i_2}(b_j)\}$ lies in the edge $b_j$ of $L$,
so its color in $J$ is $\chi_R(i_1,i_2)$. 
For every variable coordinate $j\in I$, the corresponding pair is $\{u,v\}$ and has color $\chi_J(u,v)$.
Thus, if $\chi_J(u,v)\ne\chi_R(i_1, i_2)$, the first coordinate whose pair color differs from $\chi_R(i_1, i_2)$ is the first variable coordinate, and our coloring rule gives $\phi(u)\phi(v)$ the color $\chi_J(u,v)$. 
If the two colors are equal, no coordinate differs from $\chi_R(i_1,i_2)$, and the rule
again gives the color $\chi_J(u,v)$.
Now suppose that $u,v\in V_i$ are distinct.
As shown above, the first coordinate at which $\phi(u)$ and $\phi(v)$ differ is a variable coordinate, where their entries are $u$ and $v$.
By the coloring rule within $U_i$, the pair $\{\phi(u),\phi(v)\}$ therefore has color $\chi_J(u,v)$.

Finally, for each $e=\{v_1,\cdots,v_r\}\in E(L)$, where $v_i\in V_i$, let $\vec w(e)\in\mathcal L$ be the vector whose entries are $e$ in every variable coordinate and $b_j$ in each fixed coordinate $j\notin I$.
By the definitions \eqref{eq:S-func}, \eqref{eq:def-phi}, we have
\[ S(\vec w(e)) =\{\phi(v_1),\cdots,\phi(v_r)\} =\phi(e). \]
Since $\mathcal L\subseteq S_L$ implies $S(\vec w(e))\in E(L^*)$ for every $e\in E(L)$, we obtain
\[ \mathcal L\subseteq S_L \quad\Longrightarrow\quad \phi(L)\subseteq L^*.\]
Consequently,
\[ \Pb\bigl[\phi(L)\subseteq L^*\bigr] \ge \Pb[\mathcal L\subseteq S_L] \ge\delta_1>0. \]
Since $J^*$ and $\delta_1$ depend only on $J$, $L$ and $\eta$, they witness the distribution property of $(J,L)$ for $\eta$, which proves the lemma.
\end{proof}

Duplicating a two-vertex block $u\prec v$ gives four vertices in the
order $u_1\prec v_1\prec u_2\prec v_2$. Keeping $v_1$ and $u_2$ will
allow us to exchange $u$ and $v$ whenever they lie in no common edge.
Thus, the following lemma provides the operation needed to change the
vertex order.

\begin{lemma}\label{lem:distribution-duplication}
Let $J$ be an ordered colored clique and let $L$ be an $r$-graph on $V(J)$ such that $(J,L)$ has the distribution property.
Let $B$ be a nonempty interval of $\prec_J$, and put $A=V(J)\setminus B$.
Let $\tilde J$ be an ordered colored clique obtained by replacing $B$ with two consecutive copies $B_1,B_2$ of $B$, in this order and in the position of $B$, so that for each $i\in[2]$ the map $\iota_i$ that fixes $A$ and maps $B$ onto $B_i$ in the natural way is a bijective embedding of $J$ into $\tilde J[A\cup B_i]$.
The colors of the pairs between $B_1$ and $B_2$ may be prescribed arbitrarily.
Let $\tilde L$ be the $r$-graph on $V(\tilde J)$ whose edge set is the union of the edge sets of $\iota_1(L)$ and $\iota_2(L)$.
Then $(\tilde J,\tilde L)$ also has the distribution property.
\end{lemma}

\begin{proof}
Fix $\eta\in(0,1]$, and let $J^*$ and $\delta_1>0$ witness the distribution property of $(J,L)$ for $\eta$.
Choose an integer $m_2\ge 2$ such that $m_2\delta_1>1$.

We first construct an ordered colored clique $J^{(m_2)}$ by replacing $B$, in its original position in $J$, with $m_2$ consecutive copies $B_1,\cdots,B_{m_2}$ in this order. Each $A\cup B_i$ inherits its order and colors from $J$. 
For each $i<j$, give the pairs between $B_i$ and $B_j$ the colors prescribed between the first and second blocks of $\tilde{J}$, respectively.
Thus $A\cup B_i\cup B_j$ induces a copy of $\tilde{J}$ for every $i<j$.

Let $J'$ be the ordered colored clique that consists of disjoint copies of $J^*$ and $J^{(m_2)}$, with the former preceding the latter, where all pairs between the two copies receive an arbitrary edge color of $\tilde J$; thus all colors of $J'$ occur in $\tilde J$.
By~\cref{lem:ramsey}, applied with $n=2$ to $J$ and $J'$ in place of $J_1$ and $J_2$, and to the sets of vertex colors and edge colors occurring in $\tilde J$, there is an ordered colored clique $\tilde J^*$, all of whose colors occur in $\tilde J$, such that every $2$-coloring of the copies of $J$ in $\tilde J^*$ admits a copy of $J'$ in which all copies of $J$ have the same color.

Let $\tilde{L}^*$ be a random $r$-graph on $V(\tilde{J}^*)$ such that $\Pb[S\in E(\tilde{L}^*)]\ge\eta$ for every $S\in\binom{V(\tilde{J}^*)}r$.
We color a copy of $J$ in $\tilde{J}^*$ \emph{red} if its corresponding embedding $\phi:J\to \tilde{J}^*$ satisfies
\[
 \Pb\bigl[\phi(L)\subseteq \tilde{L}^*\bigr]\ge\delta_1,
\]
and color it \emph{blue} otherwise. 
By~\cref{lem:ramsey}, there is a copy $U$ of $J'$ in $\tilde J^*$ such that all copies of $J$ contained in $U$ have the same color.
Let $\tau$ be the embedding of $J^*$ onto the copy of $J^*$ in $U$, and let $\tau^{-1}(\tilde L^*)$ be the random $r$-graph on $V(J^*)$ whose edges are the $r$-sets $S$ with $\tau(S)\in E(\tilde L^*)$.
It satisfies the same edge probability bounds, so by the choice of $J^*$ and $\delta_1$, there is an embedding $\phi'$ of $J$ into $J^*$ with $\Pb[\phi'(L)\subseteq\tau^{-1}(\tilde L^*)]\ge\delta_1$.
Thus the copy of $J$ in $U$ corresponding to $\tau\circ\phi'$ is red, and hence every copy of $J$ in $U$ is red.

Now identify $J^{(m_2)}$ with its copy in $U$.
For each $i\in[m_2]$, let
$\phi_i:J\to \tilde{J}^*$ be the natural embedding onto $A\cup B_i$, and let
$\mathcal E_i$ be the event that $\phi_i(L)\subseteq \tilde{L}^*$. Since each of
these copies is red, $\Pb[\mathcal E_i]\ge\delta_1$. We now find
two of these events that occur together with positive probability.
Let $Z$ count the number of events $\mathcal E_i$ that occur. Then we have
$\E[Z]\ge m_2\delta_1$, and $\binom{Z}{2}$ counts the pairs
of events that occur together. Since $\binom{Z}{2}\ge Z-1$, we have
\[
 \sum_{1\le i<j\le m_2}\Pb[\mathcal E_i\cap \mathcal E_j]
 = \E\binom{Z}{2}
 \ge \E[Z]-1
 \ge m_2\delta_1-1.
\]
Hence there are fixed indices $i<j$ such that
\begin{equation}
\label{eq:copy-delta-2}
 \Pb[\mathcal E_i\cap \mathcal E_j]
 \ge \frac{m_2\delta_1-1}{\binom{m_2}{2}}
 =:\delta_2>0.
\end{equation}

Let $\psi:\tilde{J} \to \tilde{J}^*$ be the natural embedding onto
$A\cup B_i\cup B_j$. Then, by the definition of $\tilde{L}$, we have
\[
 \psi(\tilde{L})=\phi_i(L)\cup\phi_j(L).
\]
Thus we have $\Pb[\psi(\tilde{L})\subseteq \tilde{L}^*]=\Pb[\mathcal E_i\cap \mathcal E_j]\ge\delta_2$.
Since $\tilde J^*$ and $\delta_2$ depend only on $J$, $L$, $\tilde J$ and $\eta$, they witness the distribution property of $(\tilde J,\tilde L)$ for $\eta$.
\end{proof}

We can now pass from consecutive blocks to a general single $r$-graph $L$.

\begin{lemma}\label{lem:distribution-single}
Let $J$ be an ordered colored clique, let $R$ be an ordered colored clique on $[r]$ with its natural order, and let $L$ be an $r$-graph on $V(J)$ with at least one edge such that $e\cong R$ for every $e\in E(L)$.
If $\prec_J$ is $1$-vanishing for $L$, then $(J,L)$ has the distribution property.
\end{lemma}

\begin{proof}
Let $W$ be the set of nonisolated vertices of $L$, and choose
a labeling $\theta:V(L)\to[r]$ witnessing that $\prec_J$ is
$1$-vanishing for $L$. Let $J_\theta$ be the ordered colored
clique obtained from $J[W]$ by ordering the vertices by increasing
$\theta$-label and retaining their original order within each label
class. Write $\prec_\theta$ for this order. For every edge $e=\{v_1,\cdots,v_r\}$ with
$v_1\prec_J\cdots\prec_J v_r$, we have $\theta(v_i)=i$ for all
$i\in[r]$. Thus the orders of $J_\theta$ and $J$ agree on every edge of $L$, so every edge of $L$ is still isomorphic to $R$ in $J_\theta$, and the restriction of $\theta$ to $W$ witnesses that $\prec_\theta$ is $1$-vanishing for $L[W]$.
Since $L[W]$ has no isolated vertices and the label classes are consecutive intervals of $\prec_\theta$ appearing in the order of their labels, \cref{lem:distribution-intervals} gives the distribution property for $(J_\theta,L[W])$.

Starting from $\prec_\theta$, we recover the original order $\prec_J$ on $W$ by a sequence of adjacent interchanges.
For a linear order $\prec$ on $W$, let $J_\prec$ be the ordered colored clique obtained from $J[W]$ by replacing its order with $\prec$, so that $J_{\prec_\theta}=J_\theta$.
Suppose that the current order $\prec$ agrees with $\prec_J$ on every edge of $L$ and that $(J_\prec,L[W])$ has the distribution property, as is the case initially.
If $\prec$ differs from $\prec_J$ on $W$, then there are two consecutive vertices $u\prec v$ with $v\prec_J u$.
These vertices lie in no common edge of $L$, since the two orders disagree on their relative order.
Let $\prec'$ be the order obtained from $\prec$ by interchanging $u$ and $v$.

Apply \cref{lem:distribution-duplication} to $(J_\prec,L[W])$ and the interval $B=\{u,v\}$ of $\prec$, obtaining two consecutive copies $(u_1,v_1)$ and $(u_2,v_2)$ of $(u,v)$, where all four pairs between them receive the color $\chi_J(u,v)$; thus all colors of the resulting $\tilde J$ occur in $J[W]$.
The map $\iota$ that fixes the vertices of $W\setminus\{u,v\}$ and sends $v$ to $v_1$ and $u$ to $u_2$ is an embedding of $J_{\prec'}$ into $\tilde J$.
Indeed, $v_1$ and $u_2$ lie in the position of $\{u,v\}$, with $v_1$ preceding $u_2$; since $\iota_1$ and $\iota_2$ are embeddings, $\iota$ preserves the vertex colors and the colors of all pairs other than $\{u,v\}$; and $\{v_1,u_2\}$ has color $\chi_J(u,v)$.
Every edge of $L$ containing $u$ avoids $v$ and is mapped by $\iota$ onto its image under $\iota_2$, and every edge avoiding $u$ is mapped onto its image under $\iota_1$; hence $\iota(e)\in E(\tilde L)$ for every $e\in E(L)$.

Now fix $\eta\in(0,1]$, let $\tilde J^*$ and $\delta$ witness the distribution property of $(\tilde J,\tilde L)$ for $\eta$, and let $L^*$ be a random $r$-graph on $V(\tilde J^*)$ with $\Pb[S\in E(L^*)]\ge\eta$ for every $S\in\binom{V(\tilde J^*)}{r}$.
If $\psi$ is an embedding of $\tilde J$ into $\tilde J^*$ with $\Pb[\psi(\tilde L)\subseteq L^*]\ge\delta$, then $\psi\circ\iota$ is an embedding of $J_{\prec'}$ into $\tilde J^*$ with $\Pb[(\psi\circ\iota)(L[W])\subseteq L^*]\ge\delta$.
Since all colors of $\tilde J^*$ occur in $\tilde J$, and hence in $J_{\prec'}$, it follows that $\tilde J^*$ and $\delta$ witness the distribution property of $(J_{\prec'},L[W])$ for $\eta$.
Moreover, $\prec'$ agrees with $\prec_J$ on every edge of $L$, and the number of pairs of vertices of $W$ ordered differently by $\prec'$ and $\prec_J$ is one less than for $\prec$.
Repeating the argument, we obtain the distribution property for $(J[W],L[W])$.

It remains to add the isolated vertices of $L$.
Fix $\eta\in(0,1]$, and let $\hat{J}$ and $\delta^*>0$ witness the distribution property of $(J[W],L[W])$ for $\eta$.
We enlarge $\hat{J}$ to an ordered colored clique $J^*$ so that every embedding of $J[W]$ into $\hat{J}$ extends to an embedding of $J$ into $J^*$.
For each copy $U$ of $J[W]$ in $\hat{J}$, with corresponding embedding $\psi_U$, add a separate set $\{x^U:x\in V(J)\setminus W\}$ of new vertices.
Insert each $x^U$ immediately before $\psi_U(w)$, where $w$ is the first vertex of $W$ after $x$ in $\prec_J$, or at the end of $\hat J$ if there is no such vertex; new vertices inserted at the same place are ordered so that, for each $U$, the vertices $x^U$ appear in the order of the vertices $x$ in $\prec_J$ (for instance, by grouping them according to $U$).
Give each $x^U$ the color $c_J(x)$, and give the pairs $\{x^U,\psi_U(u)\}$ and $\{x^U,y^U\}$, where $u\in W$ and $y\in V(J)\setminus W$, the colors $\chi_J(x,u)$ and $\chi_J(x,y)$, respectively; all remaining pairs receive an arbitrary edge color of $J$.
Then all colors of $J^*$ occur in $J$, and for each $U$, the extension $\phi_U$ of $\psi_U$ with $\phi_U(x)=x^U$ for $x\in V(J)\setminus W$ is an embedding of $J$ into $J^*$.
Indeed, $\phi_U$ preserves the colors by construction, and it preserves the order, since the vertices $x^U$ appear in the order of the vertices $x$ in $\prec_J$, and a vertex $u\in W$ precedes $x$ in $\prec_J$ if and only if it precedes the first vertex of $W$ after $x$.

Let $L^*$ be a random $r$-graph on $V(J^*)$ satisfying the required edge probability bounds.
Its restriction $L^*[V(\hat J)]$ to $V(\hat{J})$ satisfies the same bounds.
Let $\psi\colon J[W]\to\hat{J}$ be an embedding given by the distribution property for $L^*[V(\hat J)]$, let $U=\psi(W)$, so that $\psi=\psi_U$, and put $\phi=\phi_U$.
Since every edge of $L$ lies in $W$, we have
\[
 \Pb\bigl[\phi(L)\subseteq L^*\bigr]
 =
 \Pb\bigl[\psi(L[W])\subseteq L^*[V(\hat{J})]\bigr]
 \ge \delta^*.
\]
Thus $J^*$ and $\delta^*$ witness the distribution property of $(J,L)$ for $\eta$, which proves the claim.
\end{proof}

\begin{proof}[Proof of \cref{thm:selection}]
Since an edgeless $L_i$ imposes no conditions, we can omit it.
If all $L_i$ are edgeless, then the assertion holds with $J^*=J$ and $\delta=\eta$, via the identity embedding of $J$; the same holds if $|V(J)|=1$, since then every $L_i$ with an edge satisfies $r=1$ and $E(L_i)=\{V(J)\}$.
Thus, we may assume that $|V(J)|\ge2$ and that each $L_i$ has at least one edge.

Fix $\eta\in(0,1]$. For each $i\in[t]$, apply \cref{lem:distribution-single} to $(J,L_i)$, and let $J^*_i$ and $\delta_i$ witness the distribution property of $(J,L_i)$ for $\eta$.
Put $\delta=\min_{i\in[t]}\delta_i$.
Let $D$ be the ordered colored clique consisting of disjoint copies of $J_1^*,\cdots,J_t^*$, placed consecutively, where all pairs between different copies receive an arbitrary edge color of $J$.
By~\cref{lem:ramsey}, applied with $n=t$ to $J$ and $D$ in place of $J_1$ and $J_2$, and to the sets of vertex colors and edge colors occurring in $J$, there is an ordered colored clique $J^*$, all of whose colors occur in $J$, such that every $t$-coloring of the copies of $J$ in $J^*$ admits a copy of $D$ in which all copies of $J$ have the same color.

Let $L^*$ be a random $r$-graph on $V(J^*)$ satisfying the required
edge probability bounds.
Suppose that no embedding $\phi:J\to J^*$ satisfies
\[
 \Pb\bigl[\phi(L_i)\subseteq L^*\bigr]\ge\delta
 \qquad\text{for every }i\in[t].
\]
Color each copy of $J$ in $J^*$ by an index $i\in[t]$ for which $\Pb[\phi(L_i)\subseteq L^*]<\delta$, where $\phi$ is the embedding corresponding to that copy.
By the choice of $J^*$, there are a copy of $D$ in $J^*$ and an index $i\in[t]$ such that all copies of $J$ in this copy of $D$ have color $i$.
Let $\tau$ be the embedding of $J_i^*$ onto the copy of $J_i^*$ contained in this copy of $D$, and let $\tau^{-1}(L^*)$ be the random $r$-graph on $V(J_i^*)$ whose edges are the $r$-sets $S$ with $\tau(S)\in E(L^*)$.
It satisfies the same edge probability bounds, so by the choice of $J_i^*$ and $\delta_i$, there is an embedding $\phi'$ of $J$ into $J_i^*$ with $\Pb[\phi'(L_i)\subseteq\tau^{-1}(L^*)]\ge\delta_i$.
The copy of $J$ corresponding to $\tau\circ\phi'$ lies in this copy of $D$, so it has color $i$, that is, $\Pb[(\tau\circ\phi')(L_i)\subseteq L^*]<\delta\le\delta_i$, a contradiction.

Therefore the required embedding exists, and all constructions used only the vertex and edge colors of the
original $J$.
\end{proof}

\subsection{Embedding hypergraphs with layered colorings}\label{sec:embedding}
In this subsection, we prove \cref{thm:sufficiency} by using \cref{thm:selection}.

\begin{proof}[Proof of \cref{thm:sufficiency}]
Put $s=k-\ell$, fix an $s$-layered coloring $(\sigma,\lambda,\rho,\chi)$ of $F$, and let $0< \eps< 1$.
Throughout the proof, $H$ denotes a $k$-graph on $N\ge k$ vertices with $\delta_\ell(H)\ge\eps\binom{N-\ell}{k-\ell}$.
As in \cref{sub:proof-overview}, for $0\le j\le s$, we call an $(\ell+j)$-set $S\subseteq V(H)$ \emph{good} if its degree $d_H(S)$, that is, the number of edges of $H$ containing $S$, is at least $2^{-j}\eps\binom{N-\ell-j}{k-\ell-j}$, and we let $H_j$ be the $(\ell+j)$-graph on $V(H)$ whose edges are the good $(\ell+j)$-sets.
Every $\ell$-set is good by the assumption on $\delta_\ell(H)$, so $H_0$ is the complete $\ell$-graph; and since a $k$-set $S$ satisfies $d_H(S)=1$ if $S\in E(H)$ and $d_H(S)=0$ otherwise, and $0<2^{-s}\eps\le1$, we have $H_s=H$.

Let $0\le j\le s-1$ and $S\in E(H_j)$. By counting the edges of $H$ containing $S$, we have
\[ 2^{-j} \eps \binom{N-|S|}{k-|S|} \le d_H(S) = \frac{1}{k - |S|} \sum_{z \in V(H) \setminus S} d_H(S \cup \{z\}), \]
and 
\[ \sum_{z \in V(H) \setminus S} d_H(S \cup \{z\}) \le d_{H_{j+1}}(S) \binom{N- |S| - 1}{k-|S|- 1} + (N - |S|) 2^{-(j+1)} \eps \binom{N-|S| - 1}{k-|S|-1}. \]
Here $d_{H_{j+1}}(S)$ is the number of vertices $z$ with $S\cup\{z\}\in E(H_{j+1})$; for these $z$ we used $d_H(S\cup\{z\})\le\binom{N-|S|-1}{k-|S|-1}$, and for the remaining $z$ we used $d_H(S\cup\{z\})<2^{-(j+1)}\eps\binom{N-|S|-1}{k-|S|-1}$.
Combining the two displays with $\binom{N-|S|}{k-|S|}=\frac{N-|S|}{k-|S|}\binom{N-|S|-1}{k-|S|-1}$, we obtain
\begin{equation}\label{eq:layered-extension-degree}
 d_{H_{j+1}}(S) \ge 2^{-(j + 1)} \eps (N -|S|)
 \qquad\text{for every }S\in E(H_j).
\end{equation}

Let $J_F$ be the ordered colored clique on $V(F)$ with order $\sigma$ in which every vertex $v$ has color $(\lambda(v),\rho(v))$, every pair in $\partial_2F$ has its color under $\chi$, and all other pairs receive a single new color $\star\notin\mathcal C$.
Thus the vertex colors of $J_F$ lie in $\mathcal C_V=[m]\times[s]$ and its edge colors lie in $\mathcal C_E=\mathcal C\cup\{\star\}$, where $m$ and $\mathcal C$ are as in \cref{def:layered}.
For each $e\in E(F)$, write $h(e)=\max_{v\in e}\lambda(v)$ for its maximum layer.
By~\ref{condition3}, for each $h$ that occurs as the maximum layer of an edge of $F$, there is an ordered colored clique $R_h$ on $[k]$ in its natural order such that $J_F[e]\cong R_h$ whenever $h(e)=h$.
For $0\le j\le s$, let $R_{h,j}$ be the restriction of $R_h$ to its first $\ell+j$ vertices. By~\ref{condition1} and~\ref{condition2}, the first $\ell$ vertices of $R_h$ have layer less than $h$, and the remaining vertices have colors $(h,1),\cdots,(h,s)$ in order.
In particular, for $j\ge1$, color $(h,j)$ occurs exactly once in $R_{h,j}$, at the last vertex.

Now, we process the pairs $(h,j)\in[m]\times[s]$ in lexicographic order.
To see how this yields a copy of $F$, consider an edge $e$ with vertices $x_1,\cdots,x_k$ in increasing order of $\sigma$. 
Its first $\ell+j$ vertices induce $R_{h(e),j}$ in $J_F$. 
We will seek an injection $f:V(F)\to V(H)$ that maps $\{x_1,\cdots,x_{\ell+j}\}$ to an edge of
$H_j$ for every $e\in E(F)$ and $j\in[s]$. 
At $j=s$ this gives $f(e)\in E(H)$ for every edge $e$, whatever its maximum layer.

\cref{thm:selection} will choose a copy of the vertices inside a larger ordered colored clique.
To ensure that this copy still satisfies all earlier requirements,
we prove the following claim for an arbitrary ordered colored
clique $J$.

\begin{claim}\label{clm:layered-prefix-embedding}
Let $(h^*,j^*)\in[m]\times[s]$, and let $J$ be an ordered colored clique with vertex colors in $\mathcal C_V$ and edge colors in $\mathcal C_E$.
Then there exists $N_0$ such that every $k$-graph $H$ on $N\ge N_0$ vertices with $\delta_\ell(H)\ge\eps\binom{N-\ell}{k-\ell}$ admits an injection $f\colon V(J)\to V(H)$ such that, for every $(h,j)\in[m]\times[s]$ with $(h,j)\le(h^*,j^*)$ in lexicographic order for which $R_h$ is defined, we have
\begin{equation}\label{eq:layered-prefix-embedding}
 J[S]\cong R_{h,j}\quad\Longrightarrow\quad f(S)\in E(H_j)
 \qquad\text{for every }S\in\binom{V(J)}{\ell+j}.
\end{equation}
\end{claim}

\begingroup
\renewcommand{\qedsymbol}{$\blacksquare$}
\begin{proof}[Proof of \cref{clm:layered-prefix-embedding}]
We prove the claim by induction on $(h^*,j^*)$ in lexicographic order, simultaneously for all ordered colored cliques $J$ with vertex colors in $\mathcal C_V$ and edge colors in $\mathcal C_E$.

First, by~\ref{condition2}, every edge has a vertex in a layer strictly below its maximum layer.
Thus no edge has maximum layer $1$, so $R_1$ is not defined, and for $(h^*,j^*)=(1,1)$ we may take $N_0=|V(J)|$ and let $f$ be any injection.
Now let $(h^*,j^*)\ne(1,1)$, and assume that the claim holds for the preceding pair and every such $J$; the preceding pair is $(h^*,j^*-1)$ if $j^*>1$ and $(h^*-1,s)$ if $j^*=1$.
If no edge of $F$ has maximum layer $h^*$, then $R_{h^*}$ is not defined, and the claim for $(h^*,j^*)$ follows directly from the claim for the preceding pair.
The same holds if $J$ contains no copy of $R_{h^*,j^*}$, since then \eqref{eq:layered-prefix-embedding} holds trivially for $(h,j)=(h^*,j^*)$.

Thus, we may assume that $R_{h^*}$ is defined and $J$ contains a copy of $R_{h^*,j^*}$.
Let $B$ be the set of vertices of $J$ of color $(h^*,j^*)$, put $A=V(J)\setminus B$, and write $r=\ell+j^*-1$.
Then, each copy of $R_{h^*,j^*}$ in $J$ consists of $r$ vertices of $A$ followed by a single vertex $w\in B$. 
For each $w\in B$, let $L_w$ be the link of $w$ in the $(r+1)$-graph on $V(J)$ whose edges are the copies of $R_{h^*,j^*}$ in $J$.
Since every such copy containing $w$ is of the form $S\cup\{w\}$ with $S\subseteq A$, we regard $L_w$ as an $r$-graph on $A$, so that
\[
 E(L_w)=\bigl\{S\in\tbinom Ar:J[S\cup\{w\}]\cong R_{h^*,j^*}\bigr\}.
\]
Then for every $S \in E(L_w)$, one has $J[S]\cong R_{h^*,j^*-1}$.
Moreover, if $v$ occupies position $i$ in an edge of $L_w$, then the color of $\{v, w\}$ in $J$ is the color of $\{i,\ell+j^*\}$ in $R_{h^*}$.
By \ref{condition4}, these colors are distinct for $i \in[r]$. 
Thus $v$ occupies the same position in every edge of $L_w$ containing it, so the order $\prec_J$ on $A$ is $1$-vanishing for $L_w$.

Set $\eta=2^{-j^*-1}\eps$, which lies in $(0,1]$ since $\eps\le1$.
Apply \cref{thm:selection} to $J[A]$, with $R_{h^*,j^*-1}$ in place of $R$ and the family $(L_w)_{w\in B}$ in place of $L_1,\cdots,L_t$, and let $J^*$ and $\delta$ be the resulting ordered colored clique and constant for $\eta$.
Since all colors of $J^*$ occur in $J[A]$, we may apply the induction hypothesis to $J^*$ at the preceding pair.
Thus, if $N$ is sufficiently large, we obtain an injection $g\colon V(J^*)\to V(H)$ satisfying \eqref{eq:layered-prefix-embedding}, with $J^*$ in place of $J$, for all pairs $(h,j)$ preceding $(h^*,j^*)$ for which $R_h$ is defined.
In particular, if $J^*[T]\cong R_{h^*,j^*-1}$, one has $g(T)\in E(H_{j^*-1})$.
For $j^*=1$ this follows from the completeness of $H_0$, and for
$j^*>1$ it follows from the induction
hypothesis at $(h^*,j^*-1)$.

Choose $z$ uniformly from $\Omega=V(H)\setminus g(V(J^*))$.
We call an $r$-set $T\subseteq V(J^*)$ \emph{marked} if either $J^*[T]\not\cong R_{h^*,j^*-1}$, or $J^*[T]\cong R_{h^*,j^*-1}$ and $g(T)\cup\{z\}\in E(H_{j^*})$, that is, $g(T)$ lies in the link of $z$ in $H_{j^*}$.
Let $X_z$ be the random $r$-graph on $V(J^*)$ whose edges are the marked $r$-sets; it plays the role of $L^*$ in \cref{thm:selection}.
If $J^*[T]\cong R_{h^*,j^*-1}$, then by~\eqref{eq:layered-extension-degree} there are at least $2\eta(N-r)$ vertices $z'$ with $g(T)\cup\{z'\}\in E(H_{j^*})$, and at most $|V(J^*)|$ of them lie outside $\Omega$, so for $N$ sufficiently large, at least $\eta|\Omega|$ of them lie in $\Omega$.
Hence every $r$-set is marked with probability at least $\eta$.

Thus, by \cref{thm:selection}, we have an embedding $\phi:J[A]\to J^*$ such that
\begin{equation}\label{eq:layered-common-copy}
 \Pb_z\bigl[\phi(L_w)\subseteq X_z\bigr]\ge\delta
 \qquad\text{for every }w\in B.
\end{equation}
Set $f=g\circ\phi$ on $A$. For each $w\in B$ and $S\in E(L_w)$,
we have $J^*[\phi(S)]\cong R_{h^*,j^*-1}$. 
Thus \eqref{eq:layered-common-copy} gives at least $\delta|\Omega|$ choices of $z\in\Omega$ such that $f(S)\cup\{z\}\in E(H_{j^*})$ for every $S\in E(L_w)$. 
If $N$ is large enough that $\delta|\Omega|\ge|B|$, then we can choose a distinct such vertex $f(w)$ for each $w\in B$.
Since $\Omega$ is disjoint from $f(A)$, this defines an injection on
$V(J)$.

Every copy of $R_{h^*,j^*}$ in $J$ has vertex set $S\cup\{w\}$ with
$w\in B$ and $S\in E(L_w)$, so its image is an edge of $H_{j^*}$.
Now consider an earlier pair $(h,j)$ for which $R_h$ is defined.
The largest vertex color of $R_{h,j}$ is $(h,j)<(h^*,j^*)$, so no copy of $R_{h,j}$ in $J$ meets $B$, that is, every copy
$J[S]\cong R_{h,j}$ lies entirely in $A$. Since $\phi$ preserves
the order and both colorings, $J^*[\phi(S)]\cong R_{h,j}$. The
induction hypothesis on $J^*$ gives $f(S)=g(\phi(S))\in E(H_j)$.
This proves \eqref{eq:layered-prefix-embedding} for every $(h,j)\le(h^*,j^*)$ for which $R_h$ is defined.
Since the lower bounds on $N$ used above depend only on $J$, $(h^*,j^*)$, $F$ and $\eps$, this completes the induction.
\end{proof}
\endgroup

Let $N_0$ be given by \cref{clm:layered-prefix-embedding} with $(h^*,j^*)=(m,s)$ and $J=J_F$.
Let $H$ be a $k$-graph on $N\ge N_0$ vertices with $\delta_\ell(H)\ge\eps\binom{N-\ell}{k-\ell}$, and let $f^*$ be the resulting injection.
For each $e\in E(F)$, we have $J_F[e]\cong R_{h(e)}=R_{h(e),s}$ and $(h(e),s)\le(m,s)$, so \eqref{eq:layered-prefix-embedding} gives $f^*(e)\in E(H_s)=E(H)$.
Thus $f^*$ embeds $F$ into $H$, which completes the proof.
\end{proof}

\section{Applications}
\label{sec:applications}
In this section, we prove two applications of \cref{thm:main}: \cref{thm:npcomplete} in \cref{sec:complexity}, and \cref{thm:cycle-minus-edge-degrees} in \cref{sec:tight-cycles}.
Given an $s$-layered coloring $(\sigma,\lambda,\rho,\chi)$ of a $k$-graph, we call $(\lambda(v),\rho(v))$ the \emph{vertex label} of a vertex $v$.
As in \cref{sec:selection}, when an edge is listed in increasing order of $\sigma$, each of its vertices occupies a \emph{position} in $[k]$.

\subsection{The complexity of deciding zero $\ell$-degree Tur\'an density}
\label{sec:complexity}
We first recall some standard notions from complexity theory; see~\cite{GareyJohnson1979} for background.
A decision problem belongs to \(\mathrm{NP}\) if it has a polynomial-time verifier that accepts some polynomial-size certificate if and only if the input is a yes-instance.
A \emph{polynomial-time reduction} from one decision problem to another is a map, computable in polynomial time, from the instances of the first problem to those of the second that sends yes-instances to yes-instances and no-instances to no-instances.
A problem in $\mathrm{NP}$ is \emph{$\mathrm{NP}$-complete} if every problem in $\mathrm{NP}$ admits a polynomial-time reduction to it.
Since polynomial-time reductions can be composed, to show that a problem in $\mathrm{NP}$ is $\mathrm{NP}$-complete, it suffices to give a polynomial-time reduction to it from a single problem that is already known to be $\mathrm{NP}$-complete.
Throughout this subsection, $k$ and $\ell$ are fixed, and a $k$-graph $F$ is given by the list of its vertices and the list of its edges, so that the input size is of order $|V(F)|+|E(F)|$.

For the hardness part of \cref{thm:npcomplete}, we use the following two classical $\mathrm{NP}$-complete problems.
\begin{itemize}
\item \emph{Graph $k$-Colorability}: given a graph $G$, decide whether $G$ is \emph{$k$-colorable}, that is, whether there is a map $c\colon V(G)\to[k]$ with $c(u)\ne c(v)$ for every edge $uv\in E(G)$; such a map is called a \emph{proper $k$-coloring} of $G$.
This problem can be solved in polynomial time for $k=2$, but it is $\mathrm{NP}$-complete for every fixed $k\ge3$; see~\cite{GJS-1976-TCS} and~\cite[Problem~GT4]{GareyJohnson1979}.
\item \emph{Betweenness}: given a finite set $X$ and a set $\mathcal B$ of ordered triples of distinct elements of $X$, decide whether there is an order $\prec$ on $X$ such that, for every $(x,y,z)\in\mathcal B$, either $x\prec y\prec z$ or $z \prec y \prec x$, that is, $y$ lies between $x$ and $z$.
If such an order exists, then we say that it \emph{satisfies} $\mathcal B$ and that the instance $(X,\mathcal B)$ is \emph{satisfiable}.
Opatrn\'y~\cite{Opa-1979-Siam} proved that this problem is $\mathrm{NP}$-complete; see also~\cite[Problem~MS1]{GareyJohnson1979}.
\end{itemize}

\paragraph{The case $\ell=1$.}
By \cref{r-partite}, a $k$-graph $F$ satisfies $\pi_1(F)=0$ if and only if it is $k$-partite, and we reduce from Graph $k$-Colorability.
Given a graph $G$, we take, for every edge $uv\in E(G)$, a set $W_{uv}$ of $k-2$ new vertices, where these sets are pairwise disjoint, and we let $F_G$ be the $k$-graph with
\[
 V(F_G)=V(G)\cup\bigcup_{uv\in E(G)}W_{uv}
 \qquad\text{and}\qquad
 E(F_G)=\bigl\{\{u,v\}\cup W_{uv}:uv\in E(G)\bigr\}.
\]
Thus $F_G$ has $|V(G)|+(k-2)|E(G)|$ vertices and $|E(G)|$ edges.

\begin{lemma}\label{lem:reduction-colorability}
A graph $G$ is $k$-colorable if and only if $F_G$ is $k$-partite.
\end{lemma}

\begin{proof}
Suppose first that $c(\cdot)$ is a proper $k$-coloring of $G$.
For every $uv\in E(G)$, the colors $c(u)$ and $c(v)$ are distinct, and we extend $c(\cdot)$ to $W_{uv}$ by assigning the $k-2$ colors in $[k]\setminus\{c(u),c(v)\}$ bijectively to the vertices of $W_{uv}$.
Since the sets $W_{uv}$ are pairwise disjoint, this gives a map $c\colon V(F_G)\to[k]$ such that every edge of $F_G$ contains exactly one vertex of each color.
Hence the color classes of $c$ form a $k$-partition of $F_G$.

Conversely, let $V_1\cup\cdots\cup V_k$ be a $k$-partition of $F_G$, and for each $v\in V(G)$, let $c(v)$ be the index $i$ with $v\in V_i$.
For every $uv\in E(G)$, the edge $\{u,v\}\cup W_{uv}$ meets each part exactly once, and so $c(u)\ne c(v)$.
Thus $c$ is a proper $k$-coloring of $G$.
\end{proof}

\paragraph{The case $2\le\ell<k$.}
Now let $2\le\ell<k$ and put $s=k-\ell$.
Given an instance $(X,\mathcal B)$ of Betweenness, we construct a $k$-graph $F_{X,\mathcal B}$ as follows.
Let $X^{(1)}=\{x^{(1)}:x\in X\}$ and $X^{(2)}=\{x^{(2)}:x\in X\}$ be two disjoint copies of $X$.
Take a set $Y$ of $\ell-2$ vertices, a set $Z$ of $s$ vertices, and, for every $i\in[2]$ and every $\beta\in\mathcal B$, two sets $P^{(i)}_\beta$ and $Q^{(i)}_\beta$ of $s$ vertices each, where all these sets are pairwise disjoint and disjoint from $X^{(1)}\cup X^{(2)}$.
The vertex set of $F_{X,\mathcal B}$ is the union of all these sets, and its edge set is
\[
 E(F_{X,\mathcal B})=E_0\cup\bigcup_{i\in[2],\,\beta\in\mathcal B}E^{(i)}_\beta,
 \qquad\text{where}\qquad
 E_0=\bigl\{Y\cup Z\cup\{x^{(1)},y^{(2)}\}:x,y\in X\bigr\},
\]
and where, for $i\in[2]$ and $\beta=(x,y,z)\in\mathcal B$, the set $E^{(i)}_\beta$ consists of the four edges
\[
\begin{aligned}
 &Y\cup P^{(i)}_\beta\cup\{x^{(i)},y^{(i)}\}, \qquad
 &&Y\cup P^{(i)}_\beta\cup\{x^{(i)},z^{(i)}\},\\
 &Y\cup Q^{(i)}_\beta\cup\{z^{(i)},x^{(i)}\}, \qquad
 &&Y\cup Q^{(i)}_\beta\cup\{z^{(i)},y^{(i)}\}.
\end{aligned}
\]
Every edge has $(\ell-2)+s+2=k$ vertices, and $F_{X,\mathcal B}$ has $k-2+2|X|+4s|\mathcal B|$ vertices and $|X|^2+8|\mathcal B|$ edges.

Roughly speaking, the edges in $E_0$ force all vertices of one of the two copies $X^{(1)}$ and $X^{(2)}$ to have the same vertex label, and the edges in $E^{(i)}_\beta$ then force the order on this copy to satisfy $\beta$.
Indeed, the two edges through $P^{(i)}_\beta$ force $y^{(i)}$ and $z^{(i)}$ to lie on the same side of $x^{(i)}$, and the two edges through $Q^{(i)}_\beta$ force $x^{(i)}$ and $y^{(i)}$ to lie on the same side of $z^{(i)}$.

\begin{lemma}\label{lem:reduction-betweenness}
Let $2\le\ell<k$ and $s=k-\ell$.
An instance $(X,\mathcal B)$ of Betweenness is satisfiable if and only if $F_{X,\mathcal B}$ admits an $s$-layered coloring.
\end{lemma}

\begin{proof}
Write $F=F_{X,\mathcal B}$.
Suppose first that $\prec$ is an order on $X$ that satisfies $\mathcal B$.
We construct an $s$-layered coloring $(\sigma,\lambda,\rho,\chi)$ of $F$ with two layers.
Put the vertices of $Y\cup X^{(1)}\cup X^{(2)}$ in layer~$1$ with role~$1$, and put all remaining vertices in layer~$2$, where the roles $1,\cdots,s$ are assigned bijectively within each of the sets $Z$, $P^{(i)}_\beta$ and $Q^{(i)}_\beta$.
Let $\sigma$ list first the vertices of $Y$ in an arbitrary order, then the vertices of $X^{(1)}$ and then those of $X^{(2)}$, both in the order induced by $\prec$, and finally the vertices of layer~$2$ in increasing order of their roles, breaking ties arbitrarily.
Then \ref{condition1} holds.
Every edge of $F$ consists of $\ell$ vertices of layer~$1$ and $s$ vertices of layer~$2$ with roles $1,\cdots,s$.
Hence \ref{condition2} holds, every edge has maximum layer~$2$, and all edges have the same vertex labels at corresponding positions.

We now define $\chi$.
All pairs of $\partial_2F$ inside layer~$1$ receive a common color $c_0$.
Every other pair of $\partial_2F$ meets layer~$2$, and we give it the color $(a,b)\ne c_0$, where $a<b$ are the positions of its two vertices in an edge containing it.
To see that this is well defined, we check that these positions do not depend on the choice of the edge.
A vertex of layer~$2$ with role $j$ occupies position $\ell+j$ in every edge containing it.
Every vertex of $Y$ occupies the same position in all edges, since $Y$ lies in every edge and precedes all other vertices.
It remains to consider a pair $\{v,w\}$ with $v\in X^{(1)}\cup X^{(2)}$ and $w$ in layer~$2$.
If $w\in Z$, then all edges containing $w$ lie in $E_0$, and in each of them, the vertex of $X^{(1)}$ occupies position $\ell-1$ and the vertex of $X^{(2)}$ occupies position $\ell$.
If $w\in P^{(i)}_\beta$ with $\beta=(x,y,z)$, then $w$ lies in exactly two edges, and $x^{(i)}$ is the only vertex of $X^{(1)}\cup X^{(2)}$ in both of them, so it suffices to consider $v=x^{(i)}$.
Since $y$ lies between $x$ and $z$, the elements $y$ and $z$ lie on the same side of $x$, and hence $x^{(i)}$ occupies the same position in both edges.
Similarly, if $w\in Q^{(i)}_\beta$, then $z^{(i)}$ is the only vertex of $X^{(1)}\cup X^{(2)}$ in both edges containing $w$, and it occupies the same position in both of them, since $x$ and $y$ lie on the same side of $z$.
Thus $\chi$ is well defined.
In every edge, the pairs within the first $\ell$ positions have color $c_0$, and the pair at positions $a<b$ with $b>\ell$ has color $(a,b)$.
Hence all edges have the same pair colors at corresponding positions, which together with the above gives~\ref{condition3}, and \ref{condition4} also holds.
Therefore, $(\sigma,\lambda,\rho,\chi)$ is an $s$-layered coloring of $F$.

Conversely, suppose that $F$ admits an $s$-layered coloring $(\sigma,\lambda,\rho,\chi)$, and write $u\prec v$ if $\sigma(u)<\sigma(v)$.
We first show that all vertices of one of the two copies of $X$ have the same vertex label.
Let $w$ be a vertex of maximum layer in $Y\cup Z\cup X^{(1)}\cup X^{(2)}$, and choose $i\in[2]$ with $w\notin X^{(i)}$.
Fix a vertex $u\in X^{(3-i)}$, where we take $u=w$ if $w\in X^{(3-i)}$.
For every $v\in X^{(i)}$, the set $Y\cup Z\cup\{u,v\}$ is an edge in $E_0$ that contains $w$, and hence its maximum layer is $\lambda(w)$.
By~\ref{condition3}, all these edges have the same multiset of vertex labels.
Removing the labels of the common vertices in $Y\cup Z\cup\{u\}$, we see that the vertex label $(\lambda(v),\rho(v))$ is the same for all $v\in X^{(i)}$.

We next show that, for every $(x,y,z)\in\mathcal B$, the vertex $y^{(i)}$ lies between $x^{(i)}$ and $z^{(i)}$ in the order $\prec$.
Fix $\beta=(x,y,z)\in\mathcal B$, and consider the two edges
\[
 e=Y\cup P^{(i)}_\beta\cup\{x^{(i)},y^{(i)}\}
 \qquad\text{and}\qquad
 f=Y\cup P^{(i)}_\beta\cup\{x^{(i)},z^{(i)}\}.
\]
By~\ref{condition2}, the vertices in the maximum layer of an edge have pairwise distinct roles.
As $x^{(i)}$ and $y^{(i)}$ have the same vertex label, neither of them lies in the maximum layer of $e$, and likewise neither $x^{(i)}$ nor $z^{(i)}$ lies in the maximum layer of $f$.
Hence, if $w'$ is a vertex of maximum layer in $Y\cup P^{(i)}_\beta$, then $e$ and $f$ both have maximum layer $\lambda(w')$, and by~\ref{condition2}, the vertex $w'$ occupies position $p=\ell+\rho(w')$ in both edges.
Let $a$ and $b$ be the positions of $x^{(i)}$ in $e$ and in $f$, respectively.
By~\ref{condition3}, the pair of vertices at positions $b$ and $p$ of $e$ has the same color as the pair at positions $b$ and $p$ of $f$, which is $\{x^{(i)},w'\}$.
Thus the pairs at positions $\{a,p\}$ and $\{b,p\}$ of $e$ have the same color, and since $p>\ell$, \ref{condition4} gives $a=b$.
As $f$ is obtained from $e$ by replacing $y^{(i)}$ with $z^{(i)}$, the equality $a=b$ means that $y^{(i)}\prec x^{(i)}$ if and only if $z^{(i)}\prec x^{(i)}$, that is, $y^{(i)}$ and $z^{(i)}$ lie on the same side of $x^{(i)}$.
The same argument, applied to the two edges through $Q^{(i)}_\beta$, shows that $x^{(i)}$ and $y^{(i)}$ lie on the same side of $z^{(i)}$.
Together, these two facts imply that $y^{(i)}$ lies between $x^{(i)}$ and $z^{(i)}$.
Hence, the linear order on $X$ obtained from the restriction of $\prec$ to $X^{(i)}$ via the bijection $x\mapsto x^{(i)}$ satisfies $\mathcal B$, and $(X,\mathcal B)$ is satisfiable.
\end{proof}

\begin{proof}[Proof of \cref{thm:npcomplete}]
Let $k\ge3$ and $1\le\ell<k$ be fixed, and put $s=k-\ell$.
We first show that the problem belongs to $\mathrm{NP}$.
By \cref{thm:main}, a $k$-graph $F$ satisfies $\pi_\ell(F)=0$ if and only if it admits an $s$-layered coloring, and we use such a coloring $(\sigma,\lambda,\rho,\chi)$ as a certificate.
Conditions~\ref{condition1}--\ref{condition4} depend on $\lambda$ only through comparisons of layers, and on $\chi$ only through equalities of colors.
Hence, after composing $\lambda$ with the order-preserving bijection from $\lambda(V(F))$ onto $\bigl[|\lambda(V(F))|\bigr]$ and replacing $\mathcal C$ by $\chi(\partial_2F)$, we may assume that $m\le|V(F)|$ and $|\mathcal C|\le|\partial_2F|\le\binom k2|E(F)|$.
Then the certificate has size polynomial in $|V(F)|+|E(F)|$.
Moreover, \ref{condition1} can be checked by comparing consecutive vertices in the order $\sigma$, conditions~\ref{condition2} and~\ref{condition4} can be checked edge by edge, and \ref{condition3} can be checked by comparing at most $|E(F)|^2$ pairs of edges.
Thus the certificate can be verified in polynomial time, and the problem belongs to $\mathrm{NP}$.

For $\mathrm{NP}$-hardness, suppose first that $\ell=1$.
Since $\pi_1(F)=\pi(F)$, \cref{r-partite,lem:reduction-colorability} show that a graph $G$ is $k$-colorable if and only if $\pi_1(F_G)=0$.
As $F_G$ can be constructed from $G$ in polynomial time, the map $G\mapsto F_G$ is a polynomial-time reduction from Graph $k$-Colorability, which is $\mathrm{NP}$-complete since $k\ge3$.

Suppose now that $2\le\ell<k$.
By \cref{thm:main,lem:reduction-betweenness}, an instance $(X,\mathcal B)$ of Betweenness is satisfiable if and only if $\pi_\ell(F_{X,\mathcal B})=0$.
As $F_{X,\mathcal B}$ can be constructed from $(X,\mathcal B)$ in polynomial time, the map $(X,\mathcal B)\mapsto F_{X,\mathcal B}$ is a polynomial-time reduction from Betweenness.

In both cases, the problem is $\mathrm{NP}$-hard, and together with its membership in $\mathrm{NP}$, this completes the proof.
\end{proof}

\subsection{Tight cycles with consecutive edges removed}
\label{sec:tight-cycles}
In this subsection, we prove \cref{thm:cycle-minus-edge-degrees}.
We first combine \cref{thm:main} with a suspension theorem of Ai, Ding, Liu and Yang~\cite{ADL+26} to derive a necessary condition, in terms of exact transversals, for a tightly connected $k$-graph to have zero $\ell$-degree Tur\'an density (\cref{lem:tight-exact-transversals}).
We then determine the exact transversals of $F_{k,n,t}$ (\cref{lem:cycle-transversals}), and finally, we construct a $(k-\ell)$-layered coloring of $F_{k,n,t}$ whenever this necessary condition holds (\cref{lem:cycle-coloring}).

Let $F$ be a $k$-graph.
An \emph{exact transversal} of $F$ is a set of nonisolated vertices of $F$ that meets every edge of $F$ in exactly one vertex.
We say that $F$ is \emph{tightly connected} if any two of its edges can be joined by a sequence of edges in which any two consecutive edges share exactly $k-1$ vertices.
For a $(k-1)$-graph $H$, the \emph{suspension} $\mathcal S_H$ of $H$ is the $k$-graph obtained from $H$ by adding a new vertex $x$ and replacing every edge $e\in E(H)$ by $e\cup\{x\}$.
We shall use the following result.

\begin{lemma}[Suspension theorem {\cite[Theorem~1.7]{ADL+26}}]
\label{lem:suspension}
Let $2\le\ell<k$, and let $H$ be a $(k-1)$-graph.
Then $\pi_\ell(\mathcal S_H)=0$ if and only if $\pi_{\ell-1}(H)=0$.
\end{lemma}

\begin{lemma}\label{lem:tight-exact-transversals}
Let $1\le\ell<k$, and let $F$ be a tightly connected $k$-graph that is not $k$-partite.
If $\pi_\ell(F)=0$, then $F$ has $k-\ell$ pairwise disjoint exact transversals, each of size at least two.
\end{lemma}

\begin{proof}
Put $s=k-\ell$.
Since $F$ is not $k$-partite, it has at least two edges.
Let $A$ be the set of vertices that lie in every edge of $F$, and put $a=|A|$, so that $a\le k-1$.
Let $H$ be the $(k-a)$-graph with vertex set $V(F)\setminus A$ and edge set $\{e\setminus A:e\in E(F)\}$.
Then $F$ is obtained from $H$ by $a$ successive suspensions.
Moreover, $H$ is tightly connected, since two edges of $F$ share $k-1$ vertices if and only if the corresponding edges of $H$ share $k-a-1$ vertices.
Also, $H$ is not $(k-a)$-partite, since a $(k-a)$-partition of $H$ together with the singletons $\{x\}$, $x\in A$, would be a $k$-partition of $F$.
In particular, we have $k-a\ge2$, since every $1$-graph is $1$-partite.

We first show that $H$ admits an $s$-layered coloring.
We claim that
\begin{equation}\label{eq:iterated-suspension}
 \pi_{j+a}(F)=0 \quad\Longleftrightarrow\quad \pi_j(H)=0
 \qquad\text{for every }1\le j<k-a.
\end{equation}
Indeed, for $0\le i\le a$, let $H_i$ be the $(k-a+i)$-graph obtained from $H$ by $i$ successive suspensions, so that $H_0=H$ and $H_a$ is isomorphic to $F$.
For $i\in[a]$, we have $2\le j+i<k-a+i$, so \cref{lem:suspension} applied to $H_{i-1}$ with $j+i$ in place of $\ell$ shows that $\pi_{j+i}(H_i)=0$ if and only if $\pi_{j+i-1}(H_{i-1})=0$.
Combining these equivalences for $i=a,a-1,\cdots,1$ gives~\eqref{eq:iterated-suspension}.

Since $H$ is not $(k-a)$-partite, \cref{r-partite} gives $\pi_1(H)=\pi(H)>0$, and so $\pi_{a+1}(F)>0$ by~\eqref{eq:iterated-suspension}.
Hence, by~\eqref{eq:density-monotonicity}, the assumption $\pi_\ell(F)=0$ implies $\ell\ge a+2$, and then \eqref{eq:iterated-suspension} with $j=\ell-a$ gives $\pi_{\ell-a}(H)=0$.
As $(k-a)-(\ell-a)=s$, \cref{thm:main} applied to the $(k-a)$-graph $H$ shows that $H$ admits an $s$-layered coloring $(\sigma,\lambda,\rho,\chi)$.

By the choice of $A$, no vertex of $H$ lies in every edge of $H$, so every exact transversal of $H$ has at least two vertices.
Moreover, every exact transversal of $H$ is also an exact transversal of $F$.
Hence, it suffices to find $s$ pairwise disjoint exact transversals of $H$.
For $e\in E(H)$, we write $h(e)$ for the maximum layer of $e$.

Suppose first that $s\ge2$.
Let $e,f\in E(H)$ with $|e\cap f|=k-a-1$.
By~\ref{condition2}, the edge $e$ has $s\ge2$ vertices in layer $h(e)$, so at least one of them lies in $f$, and hence $h(f)\ge h(e)$.
By symmetry, we have $h(e)=h(f)$, and since $H$ is tightly connected, all edges of $H$ have the same maximum layer, say $h$.
For $j\in[s]$, let $U_j$ be the set of nonisolated vertices $v$ of $H$ with $(\lambda(v),\rho(v))=(h,j)$.
By~\ref{condition1} and~\ref{condition2}, every edge of $H$ has exactly one vertex with vertex label $(h,j)$, namely its $(\ell-a+j)$-th vertex in increasing order of $\sigma$.
Thus $U_1,\cdots,U_s$ are pairwise disjoint exact transversals of $H$.

Suppose now that $s=1$.
By~\ref{condition1}--\ref{condition3}, every edge $e$ of $H$ has exactly one vertex in layer $h(e)$, namely its last vertex, and all edges with the same maximum layer have the same layers at corresponding positions.
We assign a symbol $\psi(i)$ to every layer $i\in\lambda(V(H))$, treating the layers in increasing order.
For a set $S\subseteq V(H)$ whose layers have already received symbols, let $\psi(S)$ be the multiset $\{\psi(\lambda(v)):v\in S\}$, and for a multiset $M$ and a symbol $c$, let $M+c$ be the multiset obtained from $M$ by adding one copy of $c$.
At each stage, let $\mathcal M$ be the set of multisets $\psi(e)$ over all edges $e$ whose maximum layer has already been treated.
We maintain the following two properties:
\begin{enumerate}[label=(P\arabic*)]
\item\label{item:P1} every member of $\mathcal M$ contains a symbol of multiplicity one;
\item\label{item:P2} every multiset of $k-a-1$ symbols is contained in at most one member of $\mathcal M$.
\end{enumerate}
Both properties hold trivially at the start, when $\mathcal M=\emptyset$.
Let $i$ be the next layer to be treated.
If $i$ is not the maximum layer of any edge, then we give $i$ a new symbol, and $\mathcal M$ does not change.
Otherwise, let $e$ be an edge with $h(e)=i$, and let $M_i=\psi(e\setminus\{v\})$, where $v$ is the last vertex of $e$.
The vertices of $e\setminus\{v\}$ lie in layers below $i$, and their layers do not depend on the choice of $e$, so neither does $M_i$.
If $M_i$ is contained in some member $M$ of $\mathcal M$, which is unique by~\ref{item:P2}, then we give $i$ the unique symbol $c$ with $M=M_i+c$.
In this case, every edge $e$ with $h(e)=i$ satisfies $\psi(e)=M$, and $\mathcal M$ does not change.
Otherwise, we give $i$ a new symbol $c$, and the only new member of $\mathcal M$ is $M_i+c$.
This multiset contains $c$ exactly once, and each of its submultisets of size $k-a-1$ is either $M_i$ or contains $c$, so none of them is contained in a previous member of $\mathcal M$.
Hence \ref{item:P1} and~\ref{item:P2} continue to hold.

After all layers have been treated, $\mathcal M$ consists of all multisets $\psi(e)$ with $e\in E(H)$, and it satisfies~\ref{item:P1} and~\ref{item:P2}.
If $e,f\in E(H)$ satisfy $|e\cap f|=k-a-1$, then $\psi(e)$ and $\psi(f)$ both contain $\psi(e\cap f)$, and so $\psi(e)=\psi(f)$ by~\ref{item:P2}.
As $H$ is tightly connected, all edges of $H$ have the same multiset $M^*$ of symbols.
By~\ref{item:P1}, some symbol $c^*$ has multiplicity one in $M^*$, and hence the set of nonisolated vertices $v$ of $H$ with $\psi(\lambda(v))=c^*$ is an exact transversal of $H$.
\end{proof}

We now turn to tight cycles.
Let $n>k\ge3$ and $0\le t<n$.
Write $\mathbb Z_n=\mathbb Z/n\mathbb Z$, and identify $V(C_n^{(k)})$ with $\mathbb Z_n$, so that the edges of $C_n^{(k)}$ are the sets $e_i=\{i,i+1,\cdots,i+k-1\}$ with $i\in\mathbb Z_n$.
By symmetry, we may assume that $F_{k,n,t}$ is obtained by deleting $e_{n-t},\cdots,e_{n-1}$, so that
\[ E(F_{k,n,t})=\{e_0,e_1,\cdots,e_{n-t-1}\}. \]

\begin{lemma}\label{lem:cycle-partite}
If $k\mid n$ or $t\ge k-1$, then $F_{k,n,t}$ is $k$-partite.
\end{lemma}

\begin{proof}
If $k\mid n$, then the residue modulo $k$ of an element of $\mathbb Z_n$ is well defined, and the $k$ residue classes form a $k$-partition of $C_n^{(k)}$, and hence of $F_{k,n,t}$.
Suppose that $t\ge k-1$, and represent the vertices by the integers $0,1,\cdots,n-1$.
For $0\le i\le n-t-1$, we have $i+k-1\le n-t+k-2\le n-1$, so the edge $e_i$ consists of the $k$ consecutive integers $i,\cdots,i+k-1$.
Hence the residue classes modulo $k$ of $\{0,1,\cdots,n-1\}$ form a $k$-partition of $F_{k,n,t}$.
\end{proof}

For the rest of this subsection, we assume that $k\nmid n$ and $0\le t\le k-2$, and we write $F=F_{k,n,t}$.
Let $r\in[k-1]$ be the residue of $n$ modulo $k$.
We represent the vertices by the integers $0,1,\cdots,n-1$.
Thus, for $0\le i\le n-t-1$, the edge $e_i$ consists of the residues modulo $n$ of the $k$ consecutive integers $i,i+1,\cdots,i+k-1$.
In particular, every vertex lies in an edge: a vertex $v$ lies in $e_v$ if $v\le n-t-1$, and in $e_{n-t-1}$ otherwise.
Moreover, for $0\le i\le n-t-2$, the edge $e_{i+1}$ is obtained from $e_i$ by replacing the vertex $i$ with the vertex $i+k$, taken modulo $n$, which does not lie in $e_i$:
\begin{equation}\label{eq:slide}
 e_{i+1}=\bigl(e_i\setminus\{i\}\bigr)\cup\{i+k\}.
\end{equation}
We say that, when passing from $e_i$ to $e_{i+1}$, the vertex $i$ \emph{leaves} and the vertex $i+k$ \emph{enters}.
Consequently, a map $\phi$ on $V(F)$ takes the same multiset of values $\{\phi(v):v\in e\}$ on all edges $e$ of $F$ if and only if
\begin{equation}\label{eq:same-multiset}
 \phi(i)=\phi(i+k)\qquad\text{for every }0\le i\le n-t-2,
\end{equation}
where $i+k$ is again taken modulo $n$.

We identify $\mathbb Z_k$ with $\{0,1,\cdots,k-1\}$.
For $j\in\mathbb Z_k$, let $U_j$ be the set of vertices congruent to $j$ modulo $k$, that is, $U_j=\{j,j+k,j+2k,\cdots\}\cap\{0,1,\cdots,n-1\}$.
Finally, let $J=\{k-t-1,\cdots,k-1\}\subseteq\mathbb Z_k$, so that $\mathbb Z_k\setminus J=\{0,\cdots,k-t-2\}$.

\begin{lemma}\label{lem:cycle-transversals}
Let $k\nmid n$ and $0\le t\le k-2$.
\begin{enumerate}[label=\textup{(\roman*)}]
\item\label{item:cycle-connected} The $k$-graph $F_{k,n,t}$ is tightly connected and not $k$-partite.
\item\label{item:cycle-transversals} The exact transversals of $F_{k,n,t}$ are precisely the sets $U_j$ with $j\in J\cap(J+r)$.
In particular, they are pairwise disjoint, and all their vertices are at least $k-t-1$.
Moreover, $U_j$ has at least two vertices if and only if $j+k\le n-1$.
\item\label{item:cycle-count} The number $B$ of exact transversals of $F_{k,n,t}$ with at least two vertices is
\[
 B=
 \begin{cases}
   \bigl(t+1-(2k-n)\bigr)_+, & \text{if } k<n<2k-1,\\[2pt]
   (t+1-r)_+ + \bigl(t+1-(k-r)\bigr)_+, & \text{if } n\ge2k-1,
 \end{cases}
\]
where $x_+=\max\{x,0\}$.
\end{enumerate}
\end{lemma}

\begin{proof}
We first reformulate~\eqref{eq:same-multiset}.
Splitting it into the cases $0\le i\le n-k-1$ and $i=n-k+u$ with $0\le u\le k-t-2$, we see that a map $\phi$ on $V(F)$ takes the same multiset of values on all edges if and only if
\begin{enumerate}[label=(\alph*)]
\item\label{item:cycle-a} $\phi(i)=\phi(i+k)$ for every $0\le i\le n-k-1$, and
\item\label{item:cycle-b} $\phi(n-k+u)=\phi(u)$ for every $0\le u\le k-t-2$.
\end{enumerate}
Condition~\ref{item:cycle-a} says that $\phi$ is constant on each set $U_j$.
Given~\ref{item:cycle-a}, and since $n-k+u\in U_{u+r}$, condition~\ref{item:cycle-b} says that $\phi$ takes the same value on $U_u$ and on $U_{u+r}$ for every $0\le u\le k-t-2$.

For~\ref{item:cycle-connected}, consecutive edges share $k-1$ vertices by~\eqref{eq:slide}, so $F$ is tightly connected.
Suppose that $V_1\cup\cdots\cup V_k$ is a $k$-partition of $F$, and for each vertex $v$, let $\phi(v)$ be the index $i$ with $v\in V_i$.
Then $\{\phi(v):v\in e\}=[k]$ for every edge $e$, so by~\ref{item:cycle-a} and by~\ref{item:cycle-b} with $u=0$, the map $\phi$ takes the same value on $U_0$ and on $U_r$.
However, $0\in U_0$ and $r\in U_r$ are distinct vertices of $e_0$, a contradiction.

For~\ref{item:cycle-transversals}, let $U$ be an exact transversal of $F$, and let $\phi$ be its indicator function, which takes the multiset of values $\{1,0,\cdots,0\}$ on every edge.
By~\ref{item:cycle-a}, the set $U$ is a union of sets $U_j$.
Since $e_0=\{0,\cdots,k-1\}$ contains exactly one vertex of each $U_j$ and exactly one vertex of $U$, we have $U=U_j$ for some $j\in\mathbb Z_k$.
For $0\le u\le k-t-2$, the sets $U_u$ and $U_{u+r}$ are distinct as $r\ne0$, and $\phi$ takes the same value on them by~\ref{item:cycle-b}, so neither of them is $U_j$.
Thus neither $j$ nor $j-r$ lies in $\{0,\cdots,k-t-2\}=\mathbb Z_k\setminus J$, that is, $j\in J\cap(J+r)$.
Conversely, let $j\in J\cap(J+r)$, and let $\phi$ be the indicator function of $U_j$.
Then $\phi$ satisfies~\ref{item:cycle-a}, and it vanishes on $U_u$ and on $U_{u+r}$ for every $0\le u\le k-t-2$, so it also satisfies~\ref{item:cycle-b}.
Hence $\phi$ takes the same multiset of values on every edge as on $e_0$, which contains exactly one vertex of $U_j$, namely $j$.
As every vertex lies in an edge, $U_j$ is an exact transversal.
Finally, distinct sets $U_j$ are disjoint, the smallest vertex of $U_j$ is $j$, which is at least $k-t-1$ for $j\in J$, and $U_j$ has at least two vertices if and only if $j+k\le n-1$.

For~\ref{item:cycle-count}, by~\ref{item:cycle-transversals}, the number $B$ is the number of $j\in J\cap(J+r)$ with $j+k\le n-1$.
Let $j\in J$, that is, $k-t-1\le j\le k-1$.
If $j\le r-1$, then $j-r+k\in J$, and if $j\ge r+k-t-1$, then $j-r\in J$; in both cases, $j\in J+r$.
If $r\le j\le r+k-t-2$, then $j-r\in\{0,\cdots,k-t-2\}$, and so $j\notin J+r$.
Hence $J\cap(J+r)$ is the disjoint union of the sets $\{k-t-1,\cdots,r-1\}$ and $\{r+k-t-1,\cdots,k-1\}$, which have $(t+1-(k-r))_+$ and $(t+1-r)_+$ elements, respectively.
If $k<n<2k-1$, then $n=k+r$, so $j+k\le n-1$ means $j\le r-1$, and $B$ is the size of the first set, which is $(t+1-(2k-n))_+$.
If $n\ge2k-1$, then every $j\in J\cap(J+r)$ satisfies $j+k\le n-1$: this is clear if $n\ge2k$, and if $n=2k-1$, then $r=k-1$, so the second set is empty and $j\le r-1=k-2$.
Hence $B=|J\cap(J+r)|$ in this case, as claimed.
\end{proof}

\begin{lemma}\label{lem:cycle-coloring}
Let $k\nmid n$, $0\le t\le k-2$ and $1\le\ell<k$, and put $s=k-\ell$.
If $F_{k,n,t}$ has $s$ distinct exact transversals, each with at least two vertices, then $F_{k,n,t}$ admits an $s$-layered coloring.
\end{lemma}

\begin{proof}
Let $T_1,\cdots,T_s$ be distinct exact transversals of $F$, each with at least two vertices.
By \cref{lem:cycle-transversals}\ref{item:cycle-transversals}, these sets are pairwise disjoint, and all their vertices are at least $k-t-1$.
We put the vertices of $T_1,\cdots,T_s$ in layer~$2$ with roles $1,\cdots,s$, respectively, and all other vertices in layer~$1$ with role~$1$.
Then every edge consists of $\ell$ vertices of layer~$1$ and one vertex of each of $T_1,\cdots,T_s$.
In particular, the map that sends each vertex to its vertex label takes the same multiset of values on all edges.

To define $\sigma$, let $\mathcal D$ be the digraph on $V(F)$ with an arc from $i$ to $i+k$, taken modulo $n$, for every $0\le i\le n-t-2$; by~\eqref{eq:slide}, the arcs record which vertex enters when another one leaves.
Every vertex has in-degree and out-degree at most one in $\mathcal D$, and by~\eqref{eq:same-multiset}, the two ends of every arc have the same vertex label.
We claim that $\mathcal D$ has no directed cycle.
Indeed, a directed cycle is an orbit of the map $x\mapsto x+k$ on $\mathbb Z_n$, that is, a residue class modulo $\gcd(k,n)$, and such a class meets every set of $\gcd(k,n)$ consecutive vertices.
Since the $t+1$ consecutive vertices $n-t-1,\cdots,n-1$ have no outgoing arcs, a directed cycle would force $\gcd(k,n)>t+1$.
On the other hand, by \cref{lem:cycle-transversals}\ref{item:cycle-transversals}, we have $T_1=U_j$ for some $j\in J\cap(J+r)$.
Then $j$ and $j-r$ are distinct elements of $J$ that are congruent modulo $\gcd(k,n)$, as $\gcd(k,n)$ divides $r$, and since $J$ consists of $t+1$ consecutive integers, we get $\gcd(k,n)\le t$.
This proves the claim.
Hence $\mathcal D$ is a disjoint union of directed paths, some of which may consist of a single vertex, and each of them lies in layer~$1$ or in one of $T_1,\cdots,T_s$.
Let $\sigma$ list the vertices path by path, each path according to its direction, where we first list the paths in layer~$1$, then those in $T_1$, then those in $T_2$, and so on.
Then \ref{condition1} holds, and for every $0\le i\le n-t-2$, the vertices $i$ and $i+k$ are consecutive in $\sigma$.
Therefore, by~\eqref{eq:slide}, when passing from $e_i$ to $e_{i+1}$, the entering vertex takes the position of the leaving vertex, and
\begin{equation}\label{eq:keep-position}
 \text{every vertex of } e_i\cap e_{i+1} \text{ has the same position in } e_i \text{ and in } e_{i+1}.
\end{equation}
Moreover, in every edge, the vertices of layer~$2$ come last, in the order of their roles.
Hence \ref{condition2} holds, every edge has maximum layer~$2$, and all edges have the same vertex labels at corresponding positions.

It remains to define $\chi$.
All pairs of $\partial_2F$ inside layer~$1$ receive a common color $c_0$, and every other pair of $\partial_2F$ receives the color $(a,b)\ne c_0$, where $a<b$ are the positions of its two vertices in an edge containing it.
To see that this is well defined, let $\{v,w\}\in\partial_2F$ with $w$ in layer~$2$, and let $T\in\{T_1,\cdots,T_s\}$ be the exact transversal containing $w$.
If $v$ is also in layer~$2$, then the positions of $v$ and $w$ in every edge containing them are determined by their roles.
So suppose that $v$ is in layer~$1$.
By~\eqref{eq:keep-position}, it suffices to show that the edges containing both $v$ and $w$ are consecutive.
For a vertex $x$, the edge $e_i$ contains $x$ if and only if $x$ or $x+n$ is one of the integers $i,\cdots,i+k-1$, which lie between $0$ and $n+k-t-2<2n$.
The indices $i$ with $i\le x\le i+k-1$ are consecutive, whereas indices $i$ with $i\le x+n\le i+k-1$ exist only if $x\le k-t-2$; in this case, they are $n-k+x+1,\cdots,n-t-1$, and the former are $0,\cdots,x$.
As $w\ge k-t-1$, the edges containing $w$ are consecutive, and if $v\ge k-t-1$, then so are the edges containing $v$, and hence also those containing both.
So we may assume that $v\le k-t-2$, so that the edges containing $v$ are $e_0,\cdots,e_v$ and $e_{n-k+v+1},\cdots,e_{n-t-1}$.
If the edges containing both $v$ and $w$ were not consecutive, then $w$ would lie in one of $e_0,\cdots,e_v$ and in one of $e_{n-k+v+1},\cdots,e_{n-t-1}$, and hence in all of $e_v,e_{v+1},\cdots,e_{n-k+v+1}$.
These edges together contain the residues modulo $n$ of the $n+1$ consecutive integers $v,\cdots,n+v$, that is, all vertices.
Hence one of them contains a vertex of $T\setminus\{w\}$, which is nonempty as $|T|\ge2$, contradicting the fact that this edge meets $T$ only in $w$.
Thus $\chi$ is well defined.

In every edge, the pairs within the first $\ell$ positions have color $c_0$, and the pair at positions $a<b$ with $b>\ell$ has color $(a,b)$.
Hence all edges have the same pair colors at corresponding positions, which gives~\ref{condition3}, and \ref{condition4} also holds.
Therefore, $(\sigma,\lambda,\rho,\chi)$ is an $s$-layered coloring of $F$.
\end{proof}

We are now ready to prove \cref{thm:cycle-minus-edge-degrees}.
For $n>k\ge3$ with $k\nmid n$ and $1\le\ell<k$, let $r\in[k-1]$ be the residue of $n$ modulo $k$, and let
\begin{equation}\label{eq:threshold}
 \theta_\ell(k,n)=k-\ell-1+
 \begin{cases}
   \min\{\ell,\,2k-n\}, & \text{if } k<n<2k-1,\\[2pt]
   \min\{r,\,k-r,\,\lceil\ell/2\rceil\}, & \text{if } n\ge2k-1,
 \end{cases}
\end{equation}
be the right-hand side of the inequality in \cref{thm:cycle-minus-edge-degrees}.

\begin{proof}[Proof of \cref{thm:cycle-minus-edge-degrees}]
Put $s=k-\ell$.
If $k\mid n$ or $t\ge k-1$, then $F_{k,n,t}$ is $k$-partite by \cref{lem:cycle-partite}, and so \eqref{eq:density-monotonicity} and \cref{r-partite} give $\pi_\ell(F_{k,n,t})\le\pi_1(F_{k,n,t})=0$.
This proves the first assertion.
Moreover, if $k\nmid n$, then $\theta_\ell(k,n)\le s-1+\ell=k-1$, so the inequality $t\ge\theta_\ell(k,n)$ holds whenever $t\ge k-1$.

Now let $k\nmid n$ and $0\le t\le k-2$, and let $B$ be as in \cref{lem:cycle-transversals}\ref{item:cycle-count}.
If $\pi_\ell(F_{k,n,t})=0$, then \cref{lem:cycle-transversals}\ref{item:cycle-connected} and \cref{lem:tight-exact-transversals} give $s$ pairwise disjoint exact transversals of $F_{k,n,t}$, each with at least two vertices, and hence $B\ge s$.
Conversely, if $B\ge s$, then $F_{k,n,t}$ admits an $s$-layered coloring by \cref{lem:cycle-coloring}, and so $\pi_\ell(F_{k,n,t})=0$ by \cref{thm:main}.
Thus $\pi_\ell(F_{k,n,t})=0$ if and only if $B\ge s$, and it remains to show that $B\ge s$ if and only if $t\ge\theta_\ell(k,n)$.

Suppose first that $k<n<2k-1$.
Then $B\ge s$ if and only if $t\ge s-1+2k-n$.
Since $t\le k-2<s-1+\ell$, this is equivalent to $t\ge s-1+\min\{\ell,2k-n\}=\theta_\ell(k,n)$.

Suppose now that $n\ge2k-1$.
In this case, both $B$ and $\theta_\ell(k,n)$ depend on $r$ only through the set $\{r,k-r\}$, so we may assume that $r\le k-r$.
Then
\[ B=\max\bigl\{0,\,t+1-r,\,2(t+1)-k\bigr\}. \]
Indeed, if $t+1\le k-r$, then $B=(t+1-r)_+$ and $2(t+1)-k\le t+1-r$, while if $t+1>k-r$, then $B=2(t+1)-k\ge t+1-r>0$.
As $s\ge1$, it follows that $B\ge s$ if and only if $t+1-r\ge s$ or $2(t+1)-k\ge s$.
Since $k+s=2s+\ell$, the latter is equivalent to $t+1\ge s+\lceil\ell/2\rceil$.
Hence $B\ge s$ if and only if $t\ge s-1+\min\{r,\lceil\ell/2\rceil\}$, which is $t\ge\theta_\ell(k,n)$ as $r=\min\{r,k-r\}$.
\end{proof}

\section{Concluding remarks}\label{sec:conclusion}
We have shown that, for all $1\le\ell<k$, a $k$-graph has zero $\ell$-degree Tur\'an density if and only if it admits a $(k-\ell)$-layered coloring.
We conclude with some remarks and open problems.

\paragraph{Positive densities of tight cycles.}
\Cref{thm:cycle-minus-edge-degrees} determines exactly when $\pi_\ell(F_{k,n,t})$ vanishes, but much less is known about its value when it is positive.
Recall that $F_{k,n,0}=C_n^{(k)}$.
For instance, for every $n\ge7$ with $3\nmid n$, we have
\[
 \pi_1(F_{3,n,0})=2\sqrt{3}-3,\qquad
 \pi_1(F_{3,n,1})=\tfrac14,\qquad
 \pi_1(F_{3,n,2})=0.
\]
The first equality was proved by Kam\v{c}ev, Letzter and Pokrovskiy~\cite{KLP-2024-IMRN} for all sufficiently large $n$, and by Bodn\'ar, Le\'on, Liu and Pikhurko~\cite{BLLP-short-tight-cycles} for all $n\ge7$ with $3\nmid n$.
The second equality was proved by Balogh and Luo~\cite{BL-2024-comb} for all sufficiently large $n$, and for all $n\ge5$ with $3\nmid n$ by Bodn\'ar, Le\'on, Liu and Pikhurko~\cite{BLLP-five-cycle-minus} and, independently, by Lidick\'y, Mattes and Pfender~\cite{LMP-cycle-minus}.
The third equality follows from \cref{r-partite,lem:cycle-partite}, and all three values are in accordance with \cref{thm:cycle-minus-edge-degrees}, since $\theta_1(3,n)=2$.

For the codegree Tur\'an density, Piga, Sanhueza-Matamala and Schacht~\cite{PSS-2026-JCTB} proved that $\pi_2(F_{3,n,0})=1/3$ for all sufficiently large $n$ with $3\nmid n$.
In contrast, deleting a single edge already gives zero codegree Tur\'an density, since $\pi_2(F_{3,n,1})=0$ for every $n\ge5$ by the result of Piga, Sales and Sch\"ulke~\cite{PSS-2023-CPC}.
For $k\ge4$, Ma and Rong~\cite{MR-2026-JLMS} and, independently, Balogh, Luo and Sankar~\cite{BLS-2026-IMRN} proved that $\pi_{k-1}(F_{k,n,0})\le1/3$ for all sufficiently large $n$ such that $k\nmid n$ and $k/\gcd(k,n)$ is odd.
They also showed that equality holds in several cases, and determined $\pi_{k-1}(F_{k,n,1})$ for a set of lengths $n$ of positive density.
It would be interesting to understand how $\pi_\ell(F_{k,n,t})$ decreases as $t$ grows from $0$ to $\theta_\ell(k,n)$, where $\theta_\ell(k,n)$ is given by~\eqref{eq:threshold}.

\begin{problem}\label{prob:positive-cycle-densities}
For $n>k\ge3$ with $k\nmid n$ and $1\le\ell<k$, determine $\pi_\ell(F_{k,n,t})$ for every $0\le t<\theta_\ell(k,n)$.
\end{problem}

\paragraph{Small positive densities.}
Recall that, for $k>\ell\ge2$, zero is an accumulation point of the $\ell$-degree Tur\'an densities of $k$-graphs~\cite{PS-2026-BLMS,ADL+26}.
Hence the smallest positive value of $\pi_\ell(F)$ over all $k$-graphs $F$ on at most $n$ vertices tends to zero as $n\to\infty$.
On the other hand, by~\eqref{eq:positive-density-gap}, this value is at least $\exp\bigl(-\exp(Cn^2)\bigr)$ for some constant $C=C(k,\ell)>0$.
This leads to the following question.

\begin{question}\label{q:small-densities}
For $k>\ell\ge2$, how fast does the smallest positive value of $\pi_\ell(F)$, over all $k$-graphs $F$ on at most $n$ vertices, tend to zero as $n\to\infty$?
\end{question}

\section*{Declaration on the use of AI}
The authors used AI tools to assist in discussing proof strategies and improving exposition.
The authors have checked all statements, proofs and references and take full responsibility for the content of this paper.

\bibliographystyle{abbrv}
\bibliography{ref}

\end{document}